\documentclass[11pt,reqno]{amsart}
\usepackage[letterpaper,margin=1.12in]{geometry}
\usepackage{amsmath,amssymb,amsthm}
\usepackage{microtype}
\usepackage{tikz}
\usetikzlibrary{arrows.meta}
\usepackage[hidelinks,bookmarksnumbered]{hyperref}
\hypersetup{
  pdftitle={The big-line--big-clique conjecture is true},
  pdfauthor={Sohail (Neel) Sarkar},
  pdfkeywords={visibility graph, collinear points, projective rigidity}
}

\newtheorem{theorem}{Theorem}[section]
\newtheorem{lemma}[theorem]{Lemma}
\newtheorem{proposition}[theorem]{Proposition}
\newtheorem{corollary}[theorem]{Corollary}
\theoremstyle{definition}
\newtheorem{definition}[theorem]{Definition}
\numberwithin{equation}{section}
\numberwithin{figure}{section}
\allowdisplaybreaks[2]

\newcommand{\R}{\mathbb R}
\newcommand{\Leb}{\mathcal L}
\newcommand{\ind}{\mathbf 1}
\newcommand{\dd}{\,d}
\newcommand{\spt}{\operatorname{supp}}
\newcommand{\weak}{\rightharpoonup}
\newcommand{\vx}{\mathbf v}
\newcommand{\E}{\mathbb E}
\newcommand{\Inv}{\mathcal I}
\newcommand{\preprint}[1]{\href{https://arxiv.org/abs/#1}{arXiv:\nolinkurl{#1}}}
\newcommand{\doi}[1]{\href{https://doi.org/#1}{\nolinkurl{doi:#1}}}
\title{The big-line--big-clique conjecture is true}
\author{Sohail (Neel) Sarkar}
\address{University of Toronto, Toronto, Ontario, Canada}
\email{sohail.sarkar@mail.utoronto.ca}
\date{}

\begin{document}
\begin{abstract}
Two points of a finite planar set are visible if their open segment
contains no other point of the set. We prove the big-line--big-clique
conjecture of K\'ara, P\'or and Wood. For every $\ell,k\ge2$, every
sufficiently large finite planar set contains $\ell$ collinear points
or $k$ pairwise visible points. We argue by induction on $k$.
If the conjecture failed, a finite-field argument would give
arbitrarily large counterexamples admitting nonprojective
infinitesimal motions that preserve collinearities. By tracking
the order of the points as the direction of projection rotates,
we show that the limiting motion must be projective, contradicting
its normalization.
\end{abstract}
\maketitle

\section{Introduction}

Let $P$ be a finite set of points in the plane. Two distinct points
$p,q\in P$ are \emph{visible} if $(p,q)\cap P=\varnothing$, where
$(p,q)$ denotes the open segment joining them. Otherwise we call the
pair \emph{blocked} and each point of $(p,q)\cap P$ a \emph{blocker}.
The \emph{visibility graph} $G(P)$ has vertex set $P$ and an edge
for each visible pair.

How large can $P$ be if no line contains $\ell$ of its points and
$G(P)$ has no $K_k$? For $\ell,k\ge2$, write $N(\ell,k)$ for the
least integer $n$ such that every finite planar set of at least $n$
points contains $\ell$ collinear points or $k$ pairwise visible
points. Put $N(\ell,k)=\infty$ if there is no such $n$.
K\'ara, P\'or and Wood~\cite{KPW} conjectured that $N(\ell,k)$ is
always finite.

Deleting one point can create many visibility edges. Take the
centre of a circle and the endpoints of $m$ distinct diameters.
Removing the centre makes all $m$ opposite pairs visible. We use
convex restrictions to retain all blockers and allow edge
deletions of bounded degree.

\begin{theorem}\label{thm:main}
Let $L,k$ be positive integers and let $\Delta\ge0$ be an integer.
There is an integer $B(L,k,\Delta)$ with the following property.
Suppose that $P\subset\R^2$ is finite, $|P|\ge B(L,k,\Delta)$, and
every line contains at most $L$ points of $P$. If $G_{\mathrm{del}}$ is a subgraph
of $G(P)$ of maximum degree at most $\Delta$, then $G(P)-E(G_{\mathrm{del}})$
contains a $K_k$.
\end{theorem}

\begin{corollary}[Big-line--big-clique conjecture]\label{cor:blbc}
For every pair of integers $\ell,k\ge2$, the number $N(\ell,k)$ is finite.
\end{corollary}
\begin{proof}
Take $L=\ell-1$ and $\Delta=0$ in Theorem~\ref{thm:main}.
\end{proof}

Conversely, the conjecture implies Theorem~\ref{thm:main}.
In a visible clique of order $(k-1)(\Delta+1)+1$, colour the graph
of deleted edges properly with $\Delta+1$ colours. A largest colour
class contains a surviving $K_k$. In the induction we vary
$\Delta$ while keeping the clique size fixed.

\subsection{Earlier work}

The conjecture is immediate for $\ell\le3$. K\'ara, P\'or and
Wood~\cite{KPW} proved it for $k\le4$. Addario-Berry and
coauthors~\cite{Addario} obtained the case $(\ell,k)=(4,5)$,
as recorded by Abel et al.~\cite{Abel}. Abel et al.\ proved
the case $k=5$ for every $\ell$ by minimizing the area of a convex
pentagon with no points of the set in its interior. Bar\'at et
al.~\cite{Barat} showed that $328\ell^2$ points suffice to force
$\ell$ collinear points or a strictly convex pentagon whose closed
convex hull contains no other point of the set.

For sets with no four collinear points, Hujter and
Kisfaludi-Bak~\cite{HujterKisfaludiBak} proved that $2311$ points
force chromatic number at least six. Bonnet~\cite{Bonnet} used
this result and a weighted count of blocked pairs in a projection
order to prove $N(4,6)\le 10^{11055931}$. Cambie~\cite{Cambie}
subsequently obtained $N(4,6)\le880$. Bhattacharya et
al.~\cite{Bhattacharya} showed that every sufficiently large
finite set with no four collinear points contains seven points
with at most one blocked pair.

P\'or and Wood~\cite{PWBlockers} studied the number of blockers
needed to obstruct visibility. They also constructed a countably
infinite planar set with no four collinear points and no three
pairwise visible points~\cite{PWInfinite}.

Problems~69 and~70 in Green's list~\cite{Green} relate visibility
to the question of when many collinear triples force many points
onto a cubic. In~\cite{Sarkar} the author proved visibility bounds
when all but a bounded number of the points lie on a cubic, when
there are $O(|P|)$ lines containing exactly two points, and when the set lies on a
fixed irreducible algebraic curve. The result on ordinary lines
uses Green and Tao's structure theorem~\cite{GT}.

\subsection{Outline of the proof}

\emph{1. Induction and rigidity (Sections~\ref{sec:induction}--\ref{sec:rigid}).}
Suppose the first failure occurs at clique size $t+1$. Every
sufficiently large convex restriction contains a surviving $K_t$. Dividing it
into strips gives many blocked pairs through each outside point.
If all large counterexamples were rigid, those of any fixed large
size would form finitely many projective equivalence classes.
Overlapping restrictions would then give an injection of each larger
counterexample into one fixed finite projective plane. Hence arbitrarily large
counterexamples admit nonprojective infinitesimal motions.

\emph{2. Coordinates and velocities (Sections~\ref{sec:sweep}--\ref{sec:motion}).}
As the projection direction rotates, each swap of adjacent points
sweeps out a parallelogram. Weighted counts below a line become
Lipschitz functions on the resulting tiling. A determinant of two
gradients counts pairs. Together with the bound on blocked pairs,
this yields projective coordinates on a convex restriction in which
the point measures tend to $\xi(dx)\,dY$ on the unit square, with
$\xi$ diffuse. We normalize the motions so that the joint limiting
law $\mu$ of positions and velocities cannot lie on the graph of
a projective field.

\emph{3. The local limit (Sections~\ref{sec:secondsweep}--\ref{sec:averaging}).}
A blocker can approach an endpoint even when the endpoints stay
apart. To recover the blocker relations, we repeat the sweep in the
new coordinates, magnify the tiling by the number of points and
take a local limit. Only then do we average over expanding regions.

\emph{4. Velocities along lines (Sections~\ref{sec:lift}, \ref{sec:trans}--\ref{sec:affine}).}
For finite restrictions recovered from this limit, projection in
three dimensions gives an affine separator in the plane of abscissa
and transverse velocity. Counting each endpoint once per incident
pair gives the same limiting law on both sides. This law must lie on the
separator. Thus for almost every line $Y=a+cx$ crossing the
vertical sides of the square, the velocity $(u,v)$ satisfies
\[
 v-cu=\alpha(a,c)+\beta(a,c)x.
\]

\emph{5. The contradiction (Section~\ref{sec:identify}).}
Two slopes determine a unique velocity almost everywhere.
Smoothing in $Y$ and differentiating in $c$ show that this field
is projective, contradicting the normalization of $\mu$.

\subsection{Notation}
Point sets are finite unless stated otherwise. A \emph{diffuse}
measure has no atoms. We write $dq,dz$ for planar Lebesgue measure
and $h_\#\mu$ for the image of $\mu$ under $h$. Subscripts on
marginals specify the retained coordinates. We test weak convergence
against bounded continuous functions and vague convergence against
continuous functions of compact support~\cite{Billingsley,Kallenberg}.

\begin{center}
\begin{tabular}{@{}ll@{}}
$x,y$ & endpoint ranks in Sections~\ref{sec:sweep}--\ref{sec:normalize},
abscissas from Section~\ref{sec:secondsweep} on\\
$q_{ij}$ & position of the pair $i,j$ in the tiling\\
$M_n,H_n,T_n$ & measures of pairs, blocked pairs and triples with a chosen blocker\\
$D_q$ & vector measure representing gradients at $q$\\
$p=(a,c)^T$ & parameters of the line $Y=a+cx$ in the second sweep\\
$\mathsf M,\mathsf H,\mathsf T$ & local limits of the rescaled counting measures\\
$\widehat P,P$ & conditional pair intensity and its projection onto abscissas
\end{tabular}
\end{center}

\section{Induction and convex restrictions}\label{sec:induction}

We induct on $k$, simultaneously for all finite $L,\Delta$. The case
$k=1$ is immediate. For $k=2$ and $L\ge2$, the nearest point on each
ray from $p\in P$ is visible, so
\[
 \deg_{G(P)-E(G_{\mathrm{del}})}(p)\ge \frac{|P|-1}{L-1}-\Delta>0
\]
as soon as $|P|\ge (L-1)\Delta+2$. For $L=1$, no set of two points satisfies the
line bound.

Suppose Theorem~\ref{thm:main} fails, and let $k=t+1$ be the least
failing clique size over all finite values of the other parameters.
Then $t\ge2$, and
\begin{equation}\label{eq:pred}
 B(L',t,\Delta')<\infty
 \qquad\text{for every finite }L',\Delta'.
\end{equation}
Fix $L\ge2$ and $\Delta\ge0$ witnessing failure, and set
$B_0=B(L,t,\Delta)$. We may increase any threshold as needed. Each
parameter in \eqref{eq:pred} will be fixed before the configuration
size tends to infinity.

\begin{definition}
An \emph{admissible configuration} is a finite planar set $P$ with
at most $L$ points on each line, together with a graph
$G_{\mathrm{del}}\subseteq G(P)$ of maximum degree at most $\Delta$, such that
$G(P)-E(G_{\mathrm{del}})$ contains no $K_{t+1}$. Its remaining edges are called
\emph{surviving edges}. A \emph{convex restriction} is a set $P\cap C$
with $C$ convex.
\end{definition}

Admissible configurations have unbounded order. Convex restrictions
remain admissible. Indeed, every blocker between retained endpoints
also lies in $C$, so $G(P\cap C)=G(P)[P\cap C]$. The graph of
deleted edges is always restricted to the retained vertices.

\begin{lemma}[Blocked pairs from a fixed point]\label{lem:blocked}
If $Q$ is a convex restriction of an admissible configuration and
$p\in P\setminus Q$, then at least
\begin{equation}\label{eq:anchor}
 \left\lfloor\frac{|Q|}{B_0}\right\rfloor-\Delta
\end{equation}
points of $Q$ form blocked pairs with $p$.
\end{lemma}

\begin{proof}
Project $Q$ onto a line in a direction for which the images are
distinct. Divide the resulting order into consecutive blocks of
$B_0$ points and a remainder. Each full block is cut out of $Q$ by a strip,
so it is a convex restriction and contains a surviving $K_t$. Some vertex of that clique
is not joined to $p$ by a surviving edge, since otherwise it extends
to a $K_{t+1}$. These vertices are distinct, and at most $\Delta$ of
their pairs with $p$ are deleted edges.
\end{proof}

Applying the lemma on both sides of $p$ in a generic projection gives
at least
\begin{equation}\label{eq:globalblocked}
 \frac{|P|}{B_0}-O(1)
\end{equation}
blocked partners, where the constant depends only on $B_0,\Delta$.
A chosen blocker serves at most $L$ partners of a fixed $p$, since
all these points lie on the same line.

\section{Reduction to infinitesimal rigidity}\label{sec:rigid}

We use the notion of infinitesimal rigidity for projective
incidences studied in~\cite{BermanRigidity,Berman}. Here the lines
are determined by points, so we can write all constraints in terms
of point coordinates.

Let $P=\{p_1,\ldots,p_n\}$. An \emph{infinitesimal motion}, or
\emph{motion}, assigns a velocity $w_i\in\R^2$ to each $p_i$ so
as to preserve all collinearities to first order. For a collinear
triple, order the labels so that $p_s$ lies between $p_i$ and $p_j$.
The equation is
\begin{equation}\label{eq:flex}
 \det\bigl(p_j-p_i,w_s-(1-\theta)w_i-\theta w_j\bigr)=0,
 \qquad p_s=(1-\theta)p_i+\theta p_j,\quad 0<\theta<1.
\end{equation}
Indeed, writing $b=p_j-p_i$, the derivative of the collinearity
determinant is
\[
 \det(w_j-w_i,\theta b)+\det(b,w_s-w_i)
 =\det\bigl(b,w_s-(1-\theta)w_i-\theta w_j\bigr).
\]
We impose \eqref{eq:flex} on every collinear triple, irrespective
of the deleted edges.

Infinitesimal projective transformations have the form
\begin{equation}\label{eq:pgl}
 w(p)=d+Mp+(e\cdot p)p,
 \qquad d,e\in\R^2,\quad M\in\R^{2\times2}.
\end{equation}
Indeed, differentiate the projective map
\[
 p\longmapsto
 \frac{(I+\varepsilon M)p+\varepsilon d}{1-\varepsilon e\cdot p}
\]
at $\varepsilon=0$. Conversely, subtracting a scalar matrix from
the infinitesimal generator makes its bottom right entry zero,
giving precisely \eqref{eq:pgl}. We call a configuration
\emph{infinitesimally projectively rigid}, or simply \emph{rigid},
if all solutions of \eqref{eq:flex} have form \eqref{eq:pgl}.
A solution of the linearized equations need not extend to a
deformation.

Rigidity is projectively invariant. A projectivity multiplies each
collinearity determinant by a smooth nonzero factor. At a collinear
triple the determinant vanishes, so its differential is multiplied
by the same factor. Conjugation preserves projective motions.
Admissibility is preserved when the projective denominator has one
strict sign on the convex hull, since the map then preserves segments.

\begin{lemma}[Extension from a convex restriction]\label{lem:extend}
A motion on an admissible configuration that is projective on a
convex restriction $Q$ of size at least $B_0(\Delta+L+1)$ is
projective everywhere.
\end{lemma}

\begin{proof}
Subtract the projective motion and put $C=\operatorname{conv}(Q)$.
All velocities on $Q$ vanish, and every remaining point is outside
$C$. Proceed in increasing distance from $C$. By \eqref{eq:anchor},
$p\notin Q$ has at least $L$ blocked partners in $Q$, so two lie
on distinct lines through $p$. Every blocker
$s=(1-\theta)p+\theta q$, $q\in Q$, satisfies
\[
 \operatorname{dist}(s,C)
 \le(1-\theta)\operatorname{dist}(p,C)
 <\operatorname{dist}(p,C).
\]
Its velocity therefore vanishes. Equation~\eqref{eq:flex} makes
$w_p$ parallel to both chosen directions, hence zero. The strict
inequality also handles points at equal distance from $C$.
\end{proof}

\subsection{Reduction to one finite field}

The finite field must be independent of the configuration size.

\begin{lemma}\label{lem:reduction}
For a finite set $S\subset\R$ there is a unital ring homomorphism
from $\mathbb Z[S]$ to a finite field. Any prescribed finite list of
nonzero elements of $\mathbb Z[S]$ can be required to have nonzero
images.
\end{lemma}

\begin{proof}
Adjoin the reciprocals of the listed elements to $S$. Take a maximal
algebraically independent subset $t=(t_1,\ldots,t_r)$ of $S$ over
$\mathbb Q$. Then $\mathbb Q(S)$ is a finite extension of
$\mathbb Q(t)$, since it is generated by finitely many algebraic
elements over that field. Choose a basis $b_1=1,b_2,\ldots,b_d$
of this extension. The coordinates of all elements of $S$ and all
products $b_i b_j$ in this basis belong to
\[
 R=\mathbb Z[t_1,\ldots,t_r,1/g(t)]
\]
for a single nonzero polynomial $g$ with integer coefficients,
obtained by multiplying denominators. Hence
$\mathcal R=\bigoplus_{i=1}^d Rb_i$ is a ring containing $\mathbb Z[S]$.

Choose an integer tuple $a$ with $g(a)\ne0$ and a prime $p$ not
dividing $g(a)$. Evaluation at $a$ followed by reduction modulo $p$
maps $R$ onto $\mathbb F_p$. If $\mathfrak m$ is its kernel, the ring
$\mathcal R/\mathfrak m\mathcal R$ is a $d$-dimensional vector space
over $\mathbb F_p$, by the displayed basis construction. In particular
it is finite and nonzero. Quotienting it by a maximal ideal gives the
required finite field. The prescribed elements have inverses in
$\mathcal R$, so none maps to zero.
\end{proof}

\begin{lemma}\label{lem:prime}
There are arbitrarily large nonrigid admissible configurations.
\end{lemma}

\begin{proof}
Suppose instead that every admissible configuration of size at least
$m$ is rigid, where we take $m>4L$. We shall apply
Lemma~\ref{lem:reduction} to a finite list of points and changes of
coordinates coming entirely from configurations of size $m$.

\smallskip
\noindent\emph{Finitely many normalized configurations.}
A projective frame consists of four points, no three collinear.
Any set of more than $3L$ labels contains a frame. Choose a noncollinear
triple and then a fourth point outside the three lines it determines.
In an ordered admissible $m$-tuple, send an ordered frame to
\[
 [1:0:0],\quad[0:1:0],\quad[0:0:1],\quad[1:1:1].
\]
There is a unique such projectivity. Indeed, the first three vectors
of a frame form a basis and can be rescaled so their sum represents
the fourth point.

For each remaining label set one nonzero homogeneous coordinate equal
to one. These charts, which may differ from point to point, give
$d=2(m-4)$ free coordinates. Write down the determinant equations
for the full list of collinear triples of the tuple. Their Jacobian
has rank $d$ at the normalized tuple. A vector in its kernel pulls
back under the fixed projectivity to a motion vanishing on the frame.
Rigidity makes this motion projective. In normalized coordinates its
generator has the three coordinate vectors and their sum as
eigenvectors, hence is scalar. The kernel is therefore zero.

Choose $d$ equations with nonsingular Jacobian there, and denote the
resulting polynomial map by $f\colon\R^d\to\R^d$. To see that $f$
has only finitely many nonsingular zeros, write
\[
 f(X)-f(Y)=B(X,Y)(X-Y),\qquad B(Y,Y)=Df(Y).
\]
The entries of $B$ are polynomials. One obtains its $j$th column
by changing the $j$th coordinate alone in a telescoping sum and
dividing the corresponding difference by $X_j-Y_j$. For each
nonsingular zero $a$, the polynomial $\det B(X,a)$ is nonzero
at $a$ and vanishes at every other zero $b$, since $B(b,a)(b-a)=0$.
These polynomials are linearly independent by evaluation at the
zeros. Their degrees are bounded in terms of $f$, so they belong
to a finite-dimensional space. This proves finiteness. There are
only finitely many choices of frame indices, charts, lists of triples
and subsystems. Thus only finitely many normalized ordered tuples
can occur.

\smallskip
\noindent\emph{A common field.}
Represent each point of each tuple by a vector with one entry equal
to one. For every identification of an ordered frame of one tuple
with an ordered frame of another, take an invertible matrix for the
unique projectivity between the frames. Apply
Lemma~\ref{lem:reduction} to all coordinates and matrix entries.
Require that the matrix determinants and one nonzero two-by-two
minor for each pair of distinct points of each tuple remain nonzero.
Write $F$ for the resulting field. Every tuple now consists of
distinct points of $\mathbb P^2(F)$, and every chosen matrix is
invertible over $F$ after reduction.

\smallskip
\noindent\emph{Overlapping restrictions.}
In any admissible configuration of size $n\ge m$, take the intervals
of $m$ consecutive labels in all generic projection orders. These are
convex restrictions, so the preceding construction applies to them.
Join two intervals if their intersection contains a frame.
Within one order a slide by one position leaves $m-1>3L$ labels
in common.

Rotate the projection direction through a half-turn. At each of
finitely many exceptional directions, disjoint tied blocks reverse.
Each block contains at most $L$ labels. In an interval occupying
the same positions before and after an event, only the blocks
meeting its two ends can change membership. If the interval uses
$h$ of the $s$ labels of such a block, it loses at most
$\min(h,s-h)\le\lfloor L/2\rfloor$ of them. Thus at least
$m-L>3L$ labels remain in common. This proves connectivity.
Moreover, any two labels tie in some direction. In a nearby
generic order the whole tied block is consecutive and fits in an
interval of length $m$. Hence every pair occurs in one restriction.

\smallskip
\noindent\emph{Reduction of all labels.}
Choose a normalization for each interval and fix one as the common
coordinate system. Transport each point to this system by multiplying
the matrices along a path of overlaps. At each step the matrix
represents the actual change of coordinates because it agrees on
a shared frame. Thus different choices of interval and path for the
same label give proportional vectors over $\R$. All their two-by-two
minors vanish, so the minors still vanish after reduction. Neither
reduced vector is zero, since every matrix in the product remains
invertible. The reduced projective point is therefore well defined.

For any two labels, start in a common interval and use the same
path for both. They remain distinct. This injects all $n$ labels
into $\mathbb P^2(F)$ and gives
\[
 n\le |F|^2+|F|+1.
\]
The bound is independent of $n$, a contradiction.
\end{proof}

\section{Coplanarity of a finite lift}\label{sec:lift}

In Section~\ref{sec:trans} we will attach a third coordinate to
each point of a finite restriction. The first two coordinates will
already be limits, so they may coincide or acquire new collinearities.
We keep the labels, graph and lists of blockers of the original
configuration.

\begin{lemma}\label{lem:lift}
Let an admissible configuration have $m$ labels. Assign them
coordinates $(x_i,H_i,U_i)$, allowing coincidences. Suppose the
following conditions hold.
\begin{enumerate}
\item The points $(x_i,H_i)$ are not all collinear. Every original
      blocker projects to the closed segment between its endpoints.
\item Each $x$-value occurs at most $B_0$ times.
\item A pair with distinct $x$-values is not a deleted visibility
      edge. All its original blockers lie on its open
      three-dimensional segment and have strictly intermediate
      $x$-values.
\end{enumerate}
For all sufficiently large $m$, depending only on the fixed
parameters $L,t,\Delta$, the lifted labels are coplanar.
Consequently $U_i=a+bx_i+cH_i$ for constants $a,b,c$.
\end{lemma}

\begin{proof}
A subset of labels retaining every original blocker of each of
its pairs has the induced visibility graph in the original coordinates. If it has at least $B_0$ labels,
\eqref{eq:pred} gives a surviving $K_t$.

\medskip
\noindent\emph{Bounds on lines.}
Every line in the $(x,H)$-plane contains at most $3B_0$ labels,
counted with multiplicity. For vertical lines this follows from (2).
For a nonvertical line $\ell$, choose a label $p$ at the least positive
distance from it. Any label on $\ell$ with $x\ne x_p$ has a
surviving edge to $p$. By (3), a blocker would project strictly
between them, at a smaller positive distance from $\ell$.

The labels on $\ell$ with $x<x_p$ retain their blockers by (1).
If there were $B_0$ of them, their surviving $K_t$ would extend
by $p$. The same holds for $x>x_p$, and (2) bounds those with
$x=x_p$ by $B_0$. This proves the claim. A line in three dimensions
also contains at most $3B_0$ labels, since its projection is a line
or a point.

\medskip
\noindent\emph{Bounds on planes.}
Suppose the lift spans three dimensions. For any plane $\Pi$,
choose a label $p$ at the least positive distance from it. Separately
on each side $x<x_p$ and $x>x_p$, retain one representative of
each distinct location on $\Pi$. The distance argument makes
every representative adjacent to $p$ by a surviving edge.

In the visibility graph of these locations, delete edges whose
representatives have equal $x$-values, deleting at most $B_0$ edges
per vertex. Every remaining edge survives in the original graph.
Indeed, by (3) an original blocker would lie strictly between the
two locations in $\Pi$, on the same side of $x_p$. Its location
would therefore be present and prevent visibility. Condition (3)
also rules out a deleted edge.

Set $C_1=B(3B_0,t,B_0)$. The line bound just proved applies, so either
side having $C_1$ locations would give a $K_t$ extendible by $p$.
Each location has at most $B_0$ labels, and at most $B_0$ labels
have $x=x_p$. Every plane therefore contains at most
\[
 C_2=B_0+2B_0C_1
\]
labels.

\medskip
\noindent\emph{Projection from a point of least abscissa.}
Choose $p$ with minimal $x$ and project all labels with $x>x_p$
from $p$ to the plane $x=x_p+1$ by the map
\[
 \pi(r)=p+\frac{r-p}{x_r-x_p}.
\]
Represent each distinct projected
point by the nearest label on its ray. That representative has a
surviving edge to $p$, since a blocker would be nearer on the
same ray. The bound on labels per line gives at least $(m-B_0)/(3B_0)$ projected points.
At most $C_2$ lie on any line, since it and $p$ span a plane.

Delete projected visibility edges whose representatives have equal
original $x$-values, at degree at most $B_0$. All remaining edges
survive originally. Indeed, an original blocker
$r=(1-\theta)r_1+\theta r_2$ has $x_r>x_p$ by (3). Its projection
is strictly between the distinct endpoint images, with weights
proportional to
\[
 (1-\theta)(x_{r_1}-x_p),\qquad
 \theta(x_{r_2}-x_p).
\]
Both weights are positive, and the blocker's image is retained
regardless of its ray representative, contradicting projected
visibility.

Put $C_3=B(C_2,t,B_0)$. If $m\ge B_0+3B_0C_3$, induction supplies a
surviving $K_t$ of representatives, which extends by $p$, a
contradiction. The constants are chosen successively as
$B_0,C_1,C_2,C_3$, always using clique size $t$ in \eqref{eq:pred}.
Thus the lift is coplanar. Since its $(x,H)$-projection is not
collinear, the containing plane has a nonzero $U$-coefficient,
giving the asserted formula.
\end{proof}

\section{A sweep and its pair measures}\label{sec:sweep}

Consider a sequence of nonrigid admissible configurations of sizes
$n\to\infty$ given by
Lemma~\ref{lem:prime}. Rotate slightly and label the points
$p_i=(X_i,Y_i)$ so that $X_1<\cdots<X_n$. Put $r_i=i/n$.
The ranks are asymptotically uniform even when the abscissas
concentrate near a single point.

\subsection{The tiling}

Order the numbers $Y_i-aX_i$ as $a$ increases from $-\infty$ to
$+\infty$. The order changes from $1,\ldots,n$ to $n,\ldots,1$.
At a tie, a consecutive block of collinear points reverses.
Just before the event the block is in increasing order of $X_i$.
Resolve its reversal into adjacent swaps, using each pair once.
Disjoint tied blocks may be treated in any order. This determines
the drawing while retaining the original collinearities and
visibility relations. Projection orders of this kind are
classical~\cite{GP}.

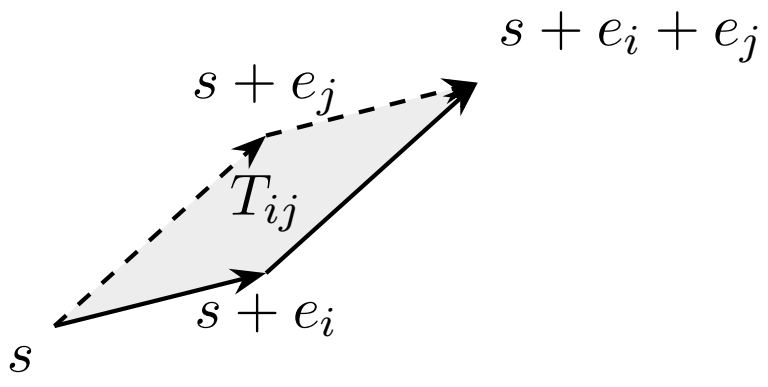
\begin{figure}[htbp]
\centering
\begin{tikzpicture}[scale=0.7,>=Stealth]
\coordinate (S) at (0,0);
\coordinate (I) at (2,0.5);
\coordinate (J) at (2,1.8);
\coordinate (T) at (4,2.3);
\fill[black!7] (S)--(I)--(T)--(J)--cycle;
\draw[thick,->] (S)--(I);
\draw[thick,->] (I)--(T);
\draw[thick,dashed,->] (S)--(J);
\draw[thick,dashed,->] (J)--(T);
\node[below left] at (S) {$s$};
\node[below] at (I) {$s+e_i$};
\node[above] at (J) {$s+e_j$};
\node[above right] at (T) {$s+e_i+e_j$};
\node at (2,1.16) {$T_{ij}$};
\end{tikzpicture}
\caption{The swap of $i<j$ replaces the lower path by the upper
path. Here $s$ is the prefix vector immediately before the two
steps. It can differ from $q_{ij}$ at a multiple tie.}
\label{fig:swap}
\end{figure}

For each order, draw a path starting at the origin with steps
$e_i=n^{-1}(1,r_i)$ taken in that order. We call an initial segment
of the order a \emph{prefix} and the sum of its steps its prefix
vector. Swapping $e_i,e_j$ for $i<j$ replaces the lower path around
their parallelogram by the upper path (Figure~\ref{fig:swap}).
Each path is a graph over the horizontal axis, and each swap
raises this graph on the interval between the two common vertices.
Thus
the tiles have disjoint interiors and fill the region between
the first and last paths. This is the usual sweep tiling
\cite{FW}, here of the convex polygon
\[
 Z_n=\sum_{i=1}^n[0,e_i].
\]
At a fixed horizontal coordinate, increasing and decreasing rank
orders give the lowest and highest points of this Minkowski sum.
The tile $T_{ij}$ has area $(r_j-r_i)/n^2$. Assign to this pair
the location
\begin{equation}\label{eq:base}
 q_{ij}=\sum_{p_s\text{ strictly below the line }p_ip_j}e_s.
\end{equation}
The points strictly below the event line form the prefix before
the entire tied block. Every point of $T_{ij}$ equals $q_{ij}$
plus a sum of at most $L$ steps with coefficients in $[0,1]$. Hence
\begin{equation}\label{eq:disttile}
 \sup_{q\in T_{ij}}|q-q_{ij}|\le \sqrt2 L/n.
\end{equation}
In particular, if $p_s$ blocks the pair $p_i,p_j$, then
$q_{is}=q_{ij}=q_{sj}$ even though the three tiles have disjoint
interiors. We use the strict lower halfplane in \eqref{eq:base}
precisely to have this equality.
Summing the first or last $\lfloor un\rfloor$ ranks shows that
$Z_n$ tends to the closure of
\[
 \Omega=\{(u,v):0<u<1,\ u^2/2<v<u-u^2/2\}.
\]
Every compact subset of $\Omega$ eventually lies in $Z_n$.

\subsection{Pairs and blockers}

Let $M_n$ place mass $n^{-2}$ at $(q_{ij},r_i,r_j)$ for each
$i<j$, and let $H_n$ retain the masses for blocked pairs.
Choose one blocker $p_s$ of each blocked pair and place mass
$n^{-2}$ at $(q_{ij},r_i,r_s,r_j)$ in $T_n$. Write $q,x,z,y$
for these coordinates. They satisfy $x<z<y$ and
\begin{equation}\label{eq:projections}
 (T_n)_{qxy}=H_n\le M_n,\qquad
 (T_n)_{qxz},(T_n)_{qzy}\le L M_n.
\end{equation}
Indeed, fixing an endpoint and its blocker leaves at most $L$
choices for the other endpoint, all with the same location
\eqref{eq:base}.

The measures have mass at most $1/2$ in fixed compact sets.
Pass to weak limits $M,H,T$~\cite{Billingsley}.
Nonnegative continuous tests preserve \eqref{eq:projections}.
The $xy$ marginal of $M$ is $dx\,dy$ on $0<x<y<1$, by Riemann
sums. The adjacent-pair bounds therefore give
$T\{x=z\}=T\{z=y\}=0$. Thus strict betweenness survives.

The tile areas also give
\begin{equation}\label{eq:area}
 \int_{q\in A}(y-x)\,dM(q,x,y)
   =\Leb^2(A\cap\Omega)\qquad(A\text{ Borel}).
\end{equation}
To see this, integrate a continuous function over $Z_n$ and
replace its value on each tile by its value at $q_{ij}$.
The total error is $o(1)$, and the resulting sum is its integral
against $(y-x)M_n$. Pass to the limit and use uniqueness of
measures. Since $y-x>0$ almost everywhere, \eqref{eq:area}
implies absolute continuity of the spatial marginal of $M$.
The outer-pair bounds give the same conclusion for $H,T$.
None of the three spatial marginals charges $\partial\Omega$.

\subsection{A weighted count of blocked pairs}

Weights let us count blocked pairs in small regions of the tiling,
both here and in Section~\ref{sec:averaging}.

\begin{lemma}\label{lem:sweep-sector}
Fix $i$ and restrict the partners $j>i$ to an interval of ranks.
Group these partners by equal slope from $p_i$, in increasing order
of slope. For each group $r=1,\ldots,m$ let $a_r$ be its size,
$b_r$ the number of its members blocked from $p_i$, and $q_r$ its
common position \eqref{eq:base}. For $m\ge1$ and weights $s_r\ge0$,
\begin{align}
 \sum_{r=1}^{m}s_r\bigl(a_r/B_0-b_r\bigr)
 &\le(1+\Delta)\left(s_m+\sum_{r<m}|s_{r+1}-s_r|\right),
 \label{eq:weighted}\\
 \sum_{r<m}|q_{r+1}-q_r|&\le 2\sqrt2.\label{eq:variation}
\end{align}
Both bounds hold also with steps $(1,X_i)/n$ if $0\le X_i\le1$
and with the partners restricted to an interval of abscissas.
\end{lemma}

\begin{proof}
The partners in any consecutive set of groups form a convex
restriction omitting $p_i$. Indeed, on $X>X_i$ the slope bounds
are linear inequalities, and the rank bounds specify a vertical
strip. Thus \eqref{eq:anchor} bounds the sum of $a_r/B_0-b_r$
on every such interval by $1+\Delta$.

For $u\ge0$, partition $\{r:s_r>u\}$ into maximal intervals.
Count each interval by its right endpoint. Integrating their
number over $u$ gives $s_m+\sum_{r<m}(s_r-s_{r+1})_+$.
Since $s_r=\int_0^\infty\ind_{\{s_r>u\}}\,du$, the interval
bound gives \eqref{eq:weighted} even when some summands are
negative.

For \eqref{eq:variation}, first follow all event lines through
$p_i$, including those with partners to its left. Each other
label changes side only at its own slope and is omitted from the
strict prefix at that event. It contributes at most twice its
step length to the total variation, and every step has length
at most $\sqrt2/n$. Passing to a subsequence of the events can
only decrease the variation. The argument applies to both
choices of steps.
\end{proof}

\begin{lemma}\label{lem:lower}
The limiting measures satisfy $H\ge B_0^{-1}M$.
\end{lemma}

\begin{proof}
Fix intervals $I,J$ of ranks and a nonnegative Lipschitz function
$\psi$ on the square containing all the $q_{ij}$. For each $i$
with $r_i\in I$, take partners with $r_j\in J$, $j>i$, and set
$s_r=\psi(q_r)$ in Lemma~\ref{lem:sweep-sector}. The right side
of \eqref{eq:weighted} is at most
\[
 (1+\Delta)\bigl(\|\psi\|_\infty+2\sqrt2\operatorname{Lip}(\psi)\bigr).
\]
An empty list contributes zero. Summing over $i$ and dividing
by $n^2$ gives
\[
 \int\psi(q)\ind_{I\times J}(x,y)
        \bigl(B_0^{-1}\,dM_n-dH_n\bigr)\le O_\psi(n^{-1}).
\]
Rank boundaries have zero limiting mass by the $xy$ marginal
of $M$. Passing to the limit proves the inequality on each
rank rectangle. Approximation of nonnegative continuous functions
by step functions in the ranks and Lipschitz functions in $q$
gives the measure inequality.
\end{proof}

\section{A determinant formula for the limiting pairs}\label{sec:det}

We examine pairs at a fixed position $q$ in the tiling. Write
\[
 M=dq\,M_q,\qquad H=dq\,H_q,\qquad T=dq\,T_q.
\]
Here the measures on the right are finite for almost every $q$.
To obtain them, disintegrate each measure over its spatial marginal
and multiply the resulting probability kernel by the density of
that marginal with respect to area
\cite[Theorems~6.3 and~6.4]{Kallenberg}.

Testing with a countable dense family of nonnegative functions
transfers the measure inequalities outside one null set. Thus
\eqref{eq:area}, \eqref{eq:projections} and Lemma~\ref{lem:lower}
give
\begin{equation}\label{eq:cond}
\begin{gathered}
 \int_{x<y}(y-x)\,dM_q=1,\qquad
 B_0^{-1}M_q\le(T_q)_{xy}\le M_q,\\
 (T_q)_{xz},(T_q)_{zy}\le L M_q,\qquad
 T_q\{x<z<y\}=T_q([0,1]^3).
\end{gathered}
\end{equation}

\subsection{Weighted prefix sums}

Let $\mathcal D$ be the countable family of continuous piecewise
linear functions on $[0,1]$ with rational breakpoints and rational
values at those breakpoints, including $0$ and $1$.
At a path vertex corresponding to a prefix $S$, prescribe
$n^{-1}\sum_{i\in S}f(r_i)$, then extend affinely over the tiles.
Call the resulting function $F_{n,f}$.

This extension is well defined and continuous. Opposite edges
of a tile have the same increment, so its corner values are
affine. At a fixed horizontal coordinate, a path vertex rises
strictly whenever its prefix changes, since a swap replaces a
smaller rank by a larger one. Thus a revisited vertex has the
same prefix. Each edge spans exactly one horizontal mesh interval,
so no other vertex lies in its relative interior. The interpolants
on adjacent tiles agree along their common edge. On $T_{ij}$, the function differs by at most
$L\|f\|_\infty/n$ from the weighted sum strictly below $p_ip_j$.
This halfplane, shifted slightly down to avoid all points,
works for every $f$.

On a tile with ranks $x<y$, the gradient $(a,b)$ satisfies
$a+xb=f(x)$ and $a+yb=f(y)$. Consequently
\begin{equation}\label{eq:grad}
 \nabla F_{n,f}
 =\frac{(yf(x)-xf(y),\ f(y)-f(x))}{y-x},
\end{equation}
with $|b|\le\operatorname{Lip}(f)$ and
$|a|\le\|f\|_\infty+\operatorname{Lip}(f)$. Convexity of $Z_n$
makes these global Lipschitz bounds. By a diagonal subsequence,
\[
 F_{n,f}\longrightarrow F_f
 \quad\text{locally uniformly on }\Omega,
 \qquad F_1(u,v)=u,\quad F_{\rm id}(u,v)=v.
\]
Rademacher's theorem~\cite{EvansGariepy} and countability give a
common set of differentiability points.

\subsection{The determinant identity}

\begin{lemma}\label{lem:det}
For almost every $q\in\Omega$ there is a finite vector measure
$D=D_q$ on $[0,1]$ such that
\begin{align}
 \nabla F_f(q)&=\int f\dd D\qquad(f\in\mathcal D),\label{eq:D}\\
 dM_q(x,y)&=\det(dD(x),dD(y))\qquad(x<y).\label{eq:det}
\end{align}
The second formula denotes the restriction of
$D_1\otimes D_2-D_2\otimes D_1$ to $x<y$.
\end{lemma}
\begin{proof}
Integrate \eqref{eq:grad} against a compactly supported spatial
test. Tile area cancels $y-x$, and replacing the test on a tile
by its value at $q_{ij}$ costs $o(1)$. Distributional convergence
of gradients then gives
\[
 \nabla F_f(q)=\int_{x<y}
 (yf(x)-xf(y),\ f(y)-f(x))\,dM_q(x,y).
\]
The right side defines $\int f\dd D$ for a finite vector measure
$D$ whose components are differences of weighted marginals of $M_q$.

On each tile,
\[
 \det(\nabla F_{n,f},\nabla F_{n,g})
 =\frac{f(x)g(y)-f(y)g(x)}{y-x}.
\]
Again tile area cancels the denominator. To pass the determinant
to the limit, use
\[
 \det(\nabla U,\nabla V)
 =\partial_u(U\partial_vV)-\partial_v(U\partial_uV).
\]
For smooth functions the mixed derivatives cancel. Smoothing
on compact subsets gives the identity for Lipschitz functions,
since the smoothed gradients converge strongly in local $L^2$.
Now set $U=F_{n,f}$, $V=F_{n,g}$. The first factor in each product
on the right converges locally uniformly. The other factor converges
weakly star in $L^\infty_{\rm loc}$ by the gradient bounds and
distributional convergence. Testing the divergence against a smooth
function therefore gives convergence of the determinants. This is the
two-dimensional weak continuity of the Jacobian~\cite{BCO}.
We obtain, simultaneously for $f,g\in\mathcal D$,
\[
 \det\left(\int f\dd D,\int g\dd D\right)
 =\int_{x<y}(f(x)g(y)-f(y)g(x))\,dM_q.
\]
Uniform approximation extends this to continuous $f,g$.
Density of sums of product functions identifies the signed
measures $D_1\otimes D_2-D_2\otimes D_1$ and
$M_q-M_q^{\rm op}$, where $M_q^{\rm op}$ interchanges the
coordinates. Restrict to $x<y$ to obtain \eqref{eq:det}.
\end{proof}

\subsection{Excluding atoms}

We apply the next lemma to both ranks and directions.

\begin{lemma}\label{lem:noatom}
Let $D$ be a finite vector measure on a bounded interval, with
values in $\R^2$. Suppose the measure
\[
 P(dx,dy)=\det(dD(x),dD(y))\quad(x<y)
\]
is nonnegative and nonzero. Suppose a finite positive measure $T$
on triples $x<z<y$ satisfies
\[
 B_0^{-1}P\le T_{xy}\le P,\qquad T_{xz},T_{zy}\le LP.
\]
Then the total variation $\rho=|D|$ is diffuse.
\end{lemma}
\begin{proof}
Write $D=b\rho$ with $|b|=1$ and put $[x,y]=\det(b(x),b(y))$.
Thus $[x,y]\ge0$ for $\rho\otimes\rho$-almost every $x<y$ and
\[
 dP(x,y)=[x,y]\,d\rho(x)d\rho(y)\quad(x<y).
\]
Since $P\ne0$, the vectors $b$ are not almost everywhere parallel
to a single vector.

Suppose $\rho\{a\}>0$. On one side of $a$ there is positive
mass of vectors not parallel to $b(a)$. Reversing ranks and
reflecting vectors if necessary, take this side to be the right.
These operations preserve determinant signs and exchange the
adjacent-pair bounds. Set
\[
 S=\{y>a:[a,y]>0\},\qquad
 d\lambda(y)=\ind_S(y)[a,y]\,d\rho(y).
\]
This nonzero measure has the same null sets as $\rho|_S$.
The part of $T$ with first coordinate $a$ has last-coordinate
marginal at least $B_0^{-1}\rho\{a\}\lambda$, by the outer
lower bound. Its intermediate coordinate lies in $S$, by the
first adjacent upper bound.

Let $s=\inf\operatorname{supp}\lambda$. Then $\lambda\{s\}=0$.
This is immediate for $s=a$. Otherwise an atom at $s$ would
require positive triple mass with endpoints $a,s$ and blocker
strictly between them, whereas the first adjacent marginal is
bounded by $L\rho\{a\}\lambda$ and has no mass below $s$.

Choose $w\in S$, $w>s$, such that $[u,w]\ge0$ for almost every
$u<w$. Fubini's theorem and the absence of an atom at $s$ permit
this choice.
For almost every $a<z<y<w$ with $z,y\in S$, expansion in the
basis $b(a),b(w)$ gives
\[
 [z,y][a,w]=[a,y][z,w]-[a,z][y,w]\le[a,y],
\]
since the subtracted term is nonnegative and $[z,w]\le1$.
For $s<r<w$, set $E=S\cap(a,r)$. A triple starting at $a$ and
ending in $E$ also has its intermediate coordinate in $E$.
The outer lower and second adjacent upper bounds imply
\[
 B_0^{-1}\rho\{a\}\lambda(E)
 \le L P\{z,y\in E:z<y\}
 \le\frac{L}{[a,w]}\rho(E)\lambda(E).
\]
Here $\lambda(E)>0$ by the definition of $s$. Cancellation gives
$\rho(E)\ge\rho\{a\}[a,w]/(B_0L)>0$, contradicting
$\rho(E)\to0$ as $r\downarrow s$. Indeed, $\lambda$ and
$\rho|_S$ have the same null sets, and $\lambda$ has no mass in
$(-\infty,s]$.
\end{proof}

In particular, $|D_q|$ is diffuse for almost every $q\in\Omega$.
Apply the lemma with $P=M_q$ and $T=T_q$ using \eqref{eq:cond}
and \eqref{eq:det}. We also have
\[
 \int dD_q=(1,0)^T,\qquad \int x\,dD_q=(0,1)^T
\]
by the coordinate functions $F_1,F_{\rm id}$.

\section{Recovering coordinates from the cut orders}\label{sec:normalize}

The ranks used in the first sweep need not reflect the distances
between abscissas. An arbitrary change of abscissa could destroy
collinearities. We recover a projective change of coordinates by
comparing the heights of nearby cuts at three abscissas.

We first give an argument that will also apply in
Section~\ref{sec:averaging}. Let $D=g\rho$ on $[0,1]$ satisfy
Lemma~\ref{lem:noatom} with pair and triple measures $P,T$, where
$\rho=|D|$ and $|g|=1$ almost everywhere. Thus $\rho$ is diffuse and
\[
 dP(x,y)=\det(g(x),g(y))\,d\rho(x)d\rho(y),\qquad x<y.
\]

Call $x$ \emph{typical} if every neighbourhood of $g(x)$ is attained
on sets of positive $\rho$-measure arbitrarily close to $x$ on
both sides, and the ordered determinant signs involving $x$ hold
for almost every other value. Almost every $x$ is typical. To prove
the first assertion, restrict $\rho$ to the inverse images of a
countable base on the unit circle. For each restriction, all support
points except the extremes and the countably many endpoints of
complementary intervals have positive measure arbitrarily close on
both sides. The complement of the support is null for that
restriction. Diffuseness removes these
exceptions. The second assertion is Fubini's theorem. All marginals
of $P,T$ are absolutely continuous with respect to $\rho$, so
almost every pair and triple below consists of typical values.

\subsection{Choosing three directions}\label{subsec:directions}

\begin{lemma}\label{lem:directions}
There are typical values $x_1<x_2<x_3$ with
$\det(g(x_1),g(x_3))>0$ such that $g(x_2)$ lies strictly inside
the cone generated by $g(x_1),g(x_3)$. The image under $g$ of
$\rho$ restricted to $(x_1,x_3)$ is diffuse.
\end{lemma}
\begin{proof}

\emph{Choose the outer values.} Choose typical $x_1<x_3$ with
\[
 \det(g(x_1),g(x_3))>0,
 \qquad P\{(x,y):x_1<x<y<x_3\}>0.
\]
To obtain both properties, sample $(x_1,z,x_3)$ from normalized
$T$, then sample $(x_1,z',z)$ by conditioning $T$ on its outer
pair $(x_1,z)$. This is legitimate because
$T_{xz}\ll P\ll T_{xy}$. The new triple has law absolutely
continuous with respect to $T$, and $(z',z)$ has law absolutely
continuous with respect to $P$. It therefore belongs to the
support of $P$ almost surely. Since $x_1<z'<z<x_3$, a small
neighbourhood has positive mass inside the stated triangle. The
original outer pair has positive determinant by its density.

Write $g_i=g(x_i)$. The determinant signs place almost every
$g(x)$, $x_1<x<x_3$, in the closed cone generated by $g_1,g_3$,
whose angle is less than $\pi$.

\medskip
\noindent\emph{Exclude atoms in the directions.}
Choose unit vectors $b_1,b_2$ with $b_1$ on the cone's bisector and
$\det(b_1,b_2)=1$. On $(x_1,x_3)$, set
\[
 d\mu=(b_1\cdot g)\,d\rho,
 \qquad h=\frac{b_2\cdot g}{b_1\cdot g}.
\]
Here $b_1\cdot g$ is bounded below by a positive constant, so
$\mu\sim\rho$ and $h$ is bounded. Moreover,
\[
 dP(x,y)=(h(y)-h(x))\,d\mu(x)d\mu(y),\qquad x<y,
\]
so $h(x)\le h(y)$ for $\mu\otimes\mu$-almost every pair $x<y$.

Restrict all variables of $P,T$ to $(x_1,x_3)$ and apply $h$
coordinatewise. The outer marginal lower bound survives restriction,
since middle values stay between their endpoints. With
$\sigma=h_\#\mu$, the transformed pair measure is
$(v-u)\,d\sigma(u)d\sigma(v)$ for $u<v$. Indeed, for
$\mu\otimes\mu$-almost every pair, $h(x)<h(y)$ implies $x<y$,
and equal $h$-values contribute zero. The transformed adjacent
marginals are still dominated by $L$ times the transformed pair
measure. They therefore give strict order in the transformed
triples, even when $T$ is singular with respect to $\rho^{\otimes3}$.

The vector measure $(1,u)^T\,d\sigma(u)$ gives exactly this
determinant density. Its pair measure is nonzero by the choice
of the outer values. Lemma~\ref{lem:noatom} shows that its total
variation, and hence $\sigma$, is diffuse. As $h$ determines the
unit direction $g$ in the cone and $\mu\sim\rho$ there, the
directions have no atoms.

In particular the two boundary rays have zero inner measure.
We may therefore choose a typical $x_2\in(x_1,x_3)$ whose
direction lies strictly inside the cone.
\end{proof}

Write $g_i=g(x_i)$ and $g_2=\alpha g_1+\beta g_3$, where
$\alpha,\beta>0$. For $(u,v)\in\mathbb Q^2$ define $w_{uv}$ by
\begin{equation}\label{eq:directions}
 \alpha g_1\cdot w_{uv}=u,\qquad
 \beta g_3\cdot w_{uv}=v.
\end{equation}
Then $g_2\cdot w_{uv}=u+v$.

\subsection{Comparisons at three abscissas}

Two cuts with the same first parameter need not have the same
height at the first abscissa. The abscissas may also approach
one another.

\begin{lemma}\label{lem:three_columns}
Let $X_{1,j}<X_{2,j}<X_{3,j}$ and let $l^j_{uv}$ be affine
functions of $X$, indexed by $(u,v)\in\mathbb Q^2$. Suppose that
for every two fixed rational pairs, eventually
\begin{align*}
 u<u'&\ \Longrightarrow\quad
 l^j_{uv}(X_{1,j})<l^j_{u'v'}(X_{1,j}),\\
 v<v'&\ \Longrightarrow\quad
 l^j_{uv}(X_{3,j})<l^j_{u'v'}(X_{3,j}),\\
 u+v<u'+v'&\ \Longrightarrow\quad
 l^j_{uv}(X_{2,j})<l^j_{u'v'}(X_{2,j}).
\end{align*}
Put
\[
 \gamma_j=\frac{X_{2,j}-X_{1,j}}{X_{3,j}-X_{1,j}},\quad
 k^j_{uv}=l^j_{uv}-l^j_{00},\quad h_j=k^j_{11}(X_{2,j}).
\]
Then $h_j>0$ eventually, and
\begin{equation}\label{eq:ordinal}
 U_j(u,v):=\frac{(1-\gamma_j)k^j_{uv}(X_{1,j})}{h_j}
 \longrightarrow\frac u2,\qquad
 V_j(u,v):=\frac{\gamma_j k^j_{uv}(X_{3,j})}{h_j}
 \longrightarrow\frac v2.
\end{equation}
\end{lemma}

\begin{proof}
The middle comparison gives $h_j>0$. Affinity gives
\[
 U_j(u,v)+V_j(u,v)=\frac{k^j_{uv}(X_{2,j})}{h_j}.
\]
Thus $U_j,V_j,U_j+V_j$ respect strict order in $u,v,u+v$,
respectively. Also $U_j(0,0)=V_j(0,0)=0$ and
$U_j(1,1)+V_j(1,1)=1$.

\medskip
\noindent\emph{Bounds.}
First take $0<u,v<1$. Eventually both terms are positive and
their sum is less than one. If only $0<v<1$ is prescribed, compare
$V_j(u,v)$ with the values at $(1/2,v_-)$ and $(1/2,v_+)$, where
$0<v_-<v<v_+<1$. Thus $0<V_j(u,v)<1$ eventually for each fixed
$u$. Similarly $0<U_j(u,v)<1$ eventually whenever $0<u<1$.

For rational $a$, comparison of the sums at $(a+3/8,1/4)$ and
$(a,3/4)$ now gives
\[
 U_j(a+3/8,1/4)<U_j(a,3/4)+1.
\]
A bound from above at $(a,3/4)$ therefore gives one at $(a+1/4,3/4)$
by strict order in the first parameter. In the other direction, a
lower bound at $(a+3/8,1/4)$ gives one at $(a+1/8,1/4)$.
Starting at $1/2$ and iterating these steps gives upper bounds
arbitrarily far to the right and lower bounds arbitrarily far to
the left. Comparing once more in the first parameter bounds
$U_j(u,v)$ for each fixed pair. Interchange the parameters to
bound $V_j(u,v)$. Each bound requires only finitely many comparisons.

\smallskip
\noindent\emph{Identification of the limits.}
From any subsequence extract simultaneous limits $U_*(u,v),V_*(u,v)$
of $U_j,V_j$ on $\mathbb Q^2$. Define three functions on $\R$ by
\[
 \begin{aligned}
 U(s)&=\sup_{u<s}U_*(u,v),& V(s)&=\sup_{v<s}V_*(u,v),\\
 H(s)&=\sup_{u+v<s}\bigl(U_*(u,v)+V_*(u,v)\bigr),
 \end{aligned}
\]
where each supremum runs over all rational pairs satisfying the
indicated inequality. The order comparisons make these functions
nondecreasing and finite. For example, any pair with first parameter
greater than $s$ supplies an upper bound for $U(s)$.

For real $s,t$, take rational $u_i\uparrow s$, $v_i\uparrow t$
strictly from below. The values $U_*(u_i,v_i)$ tend to $U(s)$,
since $u_i$ eventually exceeds every fixed rational less than $s$.
The same argument gives the limits $V(t)$ for $V_*(u_i,v_i)$ and
$H(s+t)$ for their sum. Thus
\[
 U(s)+V(t)=H(s+t)\qquad(s,t\in\R).
\]
It follows that $H-H(0)$ is additive and nondecreasing, hence
linear. So $U,V$ are affine with the same slope. For rational
$u,v$ we have $U(u)\le U_*(u,v)\le U(u+\delta)$ for every
$\delta>0$, and similarly for $V_*(u,v)$. Continuity identifies
all the original rational limits. The values at $(0,0)$ force
zero intercepts and the sum at $(1,1)$ forces slope $1/2$.
This identifies every subsequential limit and proves \eqref{eq:ordinal}.

\end{proof}

\subsection{The projective normalization}

\begin{proposition}\label{prop:product_normalization}
There are nonrigid admissible configurations of unbounded order
in the unit square, with distinct abscissas and empirical measures
converging to
\begin{equation}\label{eq:product}
 \xi(dX')\,dY'\quad\text{on }[0,1]^2,
\end{equation}
where $\xi$ is a diffuse probability measure. They are obtained
from convex restrictions by projective maps with positive
denominators on those restrictions.
\end{proposition}

\begin{proof}
\emph{Step 1. Nearby cuts.}
Choose $q\in\Omega$ where \eqref{eq:cond} and
Lemma~\ref{lem:det} hold, $|D_q|$ is diffuse and every $F_f$
with $f\in\mathcal D$ is differentiable.
Apply Lemma~\ref{lem:directions} to $D_q$ and define $w_{uv}$ by
\eqref{eq:directions}. Enumerate the rational pairs starting
with $(0,0),(1,1)$, and enumerate $\mathcal D$ starting with
$1,\mathrm{id}$. Choose $\varepsilon_j\downarrow0$ so the first
$j$ points $q+\varepsilon_j w_{uv}$ lie in a fixed compact
neighbourhood of $q$ inside $\Omega$. Then choose $n_j$ increasing
so that $n_j\varepsilon_j\ge j$, that neighbourhood lies in
$Z_{n_j}$, and the first $j$ functions $F_{n_j,f}$ differ from
$F_f$ there by at most $\varepsilon_j/j$.

For each of these positions use a tile containing it and let
$Y=l^j_{uv}(X)$ be the line of that tile shifted slightly down
to avoid all labels without changing the strict prefix.
Let $C_j(w_{uv})$ be the set of labels below the line and
$N_f(C)=\sum_{i\in C}f(r_i)$. The unused lines at stage $j$
may be chosen arbitrarily. For any fixed $w,w'$ in this family,
\begin{equation}\label{eq:witness}
 \frac{N_f(C_j(w'))-N_f(C_j(w))}{n_j\varepsilon_j}
    \longrightarrow (w'-w)\cdot\int f\,dD_q
       \qquad(f\in\mathcal D).
\end{equation}
Indeed, the error in either count relative to the interpolated
value times $n_j$ is at most $L\|f\|_\infty$. The conclusion
follows from differentiability at $q$ and \eqref{eq:D}.

\medskip
\noindent\emph{Step 2. From counts to heights.}
Suppose $x$ is typical and $g(x)\cdot(w'-w)>0$. On each side
of $x$, choose a nonnegative test, supported away from $x$, for
which \eqref{eq:witness} is positive. Typicality supplies positive
$\rho$-measure on which the directional evaluation is positive.
The positive part of the signed measure $(w'-w)\cdot D_q$ is
therefore nonzero in each of the two open intervals. Regularity
gives nonnegative continuous tests of positive integral there.
Approximate them by nonnegative tests in $\mathcal D$ with
supports still inside those intervals.

A positive count difference requires a label below the second
cut but not the first. There is such a label on each side of $x$.
The difference of the affine cut heights is therefore positive
throughout the intervening interval, including every sequence of
abscissas whose ranks tend to $x$. Reverse the argument for a
negative comparison.

Choose actual abscissas $X_{i,j}$ with ranks tending to $x_i$.
The three evaluations of $w_{uv}$ give the hypotheses of
Lemma~\ref{lem:three_columns}. Use its notation
$\gamma_j,h_j,U_j,V_j$ and conclusion \eqref{eq:ordinal}.

\medskip
\noindent\emph{Step~3. The change of coordinates.}
Suppress $j$ on $X_1,X_2,X_3$ and define
\[
 s=\frac{X-X_1}{X_3-X_1},\qquad
 \omega_j(s)=\frac{1-s}{1-\gamma_j}+\frac{s}{\gamma_j},
\]
\[
 X'=\frac{s/\gamma_j}{\omega_j(s)},\qquad
 Y'=\frac{2\bigl(Y-l^j_{00}(X)\bigr)}{h_j\omega_j(s)}.
\]
This is a nonsingular projective map with positive denominator
on $X_1\le X\le X_3$. Both numerators and the denominator are affine,
the second numerator has nonzero $Y$-coefficient, and
\[
 \frac{dX'}{ds}=\frac1{\gamma_j(1-\gamma_j)\omega_j(s)^2}>0.
\]
It sends the three abscissas to $0,1/2,1$. Affinity transforms
the cut $(u,v)$ to height
\[
 2(1-X')U_j(u,v)+2X'V_j(u,v)
 \longrightarrow (1-X')u+X'v
\]
uniformly on $0\le X'\le1$.

\medskip
\noindent\emph{Step 4. Limiting abscissas.}
For $\rho$-almost every $x\in(x_1,x_3)$, $x$ is typical
and $g(x)$ belongs to the cone above. For such an $x$, write
\[
 g(x)=a(x)\alpha g_1+b(x)\beta g_3,
 \qquad \tau(x)=\frac{b(x)}{a(x)+b(x)}.
\]
The coefficients are nonnegative and not both zero. Every sequence
of labels with ranks tending to $x$ has normalized abscissas
tending to $\tau(x)$. Indeed, whenever $a(x)u+b(x)v\ne0$, Step~2
shows that the height difference of the $(u,v)$ and $(0,0)$ cuts at
these labels eventually has the sign of this expression. If a subsequential abscissa limit were
$s'\ne\tau(x)$, some rational $(u,v)$ would give opposite strict
signs for this form and $(1-s')u+s'v$, contradicting Step~3.
The witnesses in Step~2 make the comparison hold throughout a
neighbourhood of $x$.

The value $\tau$ determines the direction of $g$, just as $h$
does. Since $h_\#\mu$ is diffuse and $\mu\sim\rho$, the law
of $\tau$ under the restricted $\rho$ is diffuse.

\medskip
\noindent\emph{Step 5. A convex restriction.}
On $(x_1,x_3)$, let $\nu=w_{11}\cdot D_q$. It is positive,
diffuse and equivalent to $\rho$, since $w_{11}\cdot g=a+b>0$.
Choose a closed interval $I$ of positive $\nu$-measure, leaving
positive measure on both sides inside $(x_1,x_3)$.

Choose nonnegative tests of positive $\nu$-integral supported in
the two margins. For rational $0\le u<u'\le1$, we have
$w_{u'u'}-w_{uu}=(u'-u)w_{11}$. By \eqref{eq:witness}, both
test counts increase. Step~2 therefore orders the two cuts
strictly throughout a fixed neighbourhood of $I$, for large $j$.
On this neighbourhood the difference of rank counting measures
is nonnegative. After division by $n_j\varepsilon_j$ it converges
there against compactly supported continuous tests to $(u'-u)\nu$.
Indeed a piecewise linear cutoff equal to one on a given compact
set bounds the masses there, so uniform approximation extends
\eqref{eq:witness} to those tests. We may restrict to $I$ because
its endpoints have zero $\nu$-measure.

Retain labels with ranks in $I$ between cuts $(0,0)$ and $(1,1)$.
This is a convex restriction, of size
\[
 n_j\varepsilon_j\nu(I)+o(n_j\varepsilon_j)\longrightarrow\infty.
\]
The transformed cut $(u,u)$ has height tending uniformly to $u$.
For $0<t<1$ sandwich the count below $Y'=t$ between the counts
below the cuts at rational $u<t<u'$. Against a nonnegative
continuous rank test $\varphi$, the normalized bounds tend to
$u\int_I\varphi\,d\nu/\nu(I)$ and $u'\int_I\varphi\,d\nu/\nu(I)$.
Letting $u,u'$ tend to $t$ gives the joint limiting law
$(\nu|_I/\nu(I))\otimes dY'$ for rank and height. The two outer
cuts converge uniformly to heights zero and one.

In a joint subsequential limit of rank, abscissa and height, the
rank marginal is $\nu|_I/\nu(I)$. Almost every such rank is
typical. Approximate a support point by actual labels and apply
Step~4 to see that the abscissa above rank $x$ must be $\tau(x)$. Thus
\eqref{eq:product} holds with
\[
 \xi=\tau_\#\left(\frac{\nu|_I}{\nu(I)}\right),
\]
which is diffuse. A vertical affine change tending to the identity puts the whole
restriction in the unit square without changing the limit.

A positive denominator preserves admissibility.
By Lemma~\ref{lem:extend}, all sufficiently large restrictions
still have a nonprojective motion. The coordinate change
preserves nonrigidity, and $X'$ is strictly increasing.
\end{proof}

We now drop the primes and denote the new orders by $n$.
The measure $\xi$ need not be absolutely continuous.

\section{Normalizing the motions}\label{sec:motion}

Choose a nonprojective motion on each configuration from
Section~\ref{sec:normalize}. Scaling by the largest velocity could
leave only a vanishing fraction of points with appreciable velocity.
We instead fix a quantile of the residuals after subtracting a
projective field.

\subsection{A quantile normalization}

Fix $0<\eta<1/(100B_0(L+1))$ and $k_n=\lceil(1-\eta)n\rceil$.
For a motion $(w_i)$ and a projective field $W$ as in
\eqref{eq:pgl}, let $r_n(W)$ be the $k_n$-th smallest of the
residuals $|w_i-W(p_i)|$.

\begin{lemma}\label{lem:quantile}
The minimum of $r_n(W)$ over projective fields is attained. For a
nonprojective motion and all sufficiently large $n$, it is positive.
\end{lemma}
\begin{proof}
For each set $I$ of $k_n$ labels, the minimum of
$\max_{i\in I}|w_i-W(p_i)|$ is a distance to a linear subspace
of a finite-dimensional normed space, hence is attained. Take the
least of these finitely many minima.

If this minimum is zero, subtract a minimizing field. At most
$\eta n$ velocities remain nonzero. For any $i$,
\eqref{eq:globalblocked} supplies at least $n/B_0-O(1)$ blocked
partners. Choose a blocker for each. Discard partners with
nonzero velocity or a chosen blocker of nonzero velocity. This
discards at most $(L+1)\eta n$, since a blocker serves at most $L$
partners of $i$. More than $L$ partners remain for large $n$,
so two lie on distinct lines through $p_i$. Equation~\eqref{eq:flex}
forces $w_i$ to be parallel to both lines, hence zero. This holds
for every $i$, contrary to the original motion being nonprojective.
\end{proof}

Subtract a minimizing field and divide by the positive minimum.
For every projective field $W$, the resulting velocities satisfy
\begin{equation}\label{eq:quant}
 \#\{i:|w_i|\le1\}\ge k_n,\qquad
 \#\{i:|w_i-W(p_i)|<1\}<k_n.
\end{equation}

\subsection{Tightness}

\begin{lemma}\label{lem:tight}
The empirical laws of the normalized velocities are tight.
\end{lemma}
\begin{proof}
Choose $\delta>0$ so that every strip of width $2\delta$
contains fewer than $n/(4B_0)$ points for all large $n$.
Otherwise, for some $n_j\to\infty$, strips
$|a_j\cdot p-b_j|\le\delta_j$ with $|a_j|=1$ and
$\delta_j\to0$ would have empirical mass at least $1/(4B_0)$.
Their offsets are bounded since they meet the unit square.
Pass to a subsequence with $(a_j,b_j)\to(a,b)$. On the $j$th
strip inside the square,
\[
 |a\cdot p-b|\le \sqrt2\,|a_j-a|+|b_j-b|+\delta_j.
\]
The closed-set inequality applied to shrinking closed
neighbourhoods of $a\cdot p=b$ would give this line positive
mass under $\xi(dx)\,dY$, a contradiction.

At a point with $|w_i|>K\ge1$, retain blocked partners whose own
and chosen blocker's velocities have norm at most one, and which
lie outside the strip through $p_i$ parallel to $w_i$. By \eqref{eq:globalblocked} the number retained is at least
\[
 n/B_0-O(1)-(L+1)\eta n-n/(4B_0)\ge n/(2B_0)
\]
for large $n$, uniformly in $K$. If
$p_s=(1-\theta)p_i+\theta p_j$ is the chosen blocker, the
component of $w_i$ perpendicular to $p_j-p_i$ has absolute value
at least $K\delta/\sqrt2$. Projecting \eqref{eq:flex} in this
direction gives
\[
 (1-\theta)K\delta/\sqrt2\le2,
 \qquad |p_s-p_j|\le4/(K\delta).
\]
Each ordered pair $(s,j)$ accounts for at most $L$ choices of
$i$, all on the line through $p_s,p_j$. Therefore
\begin{equation}\label{eq:velocitytail}
 \frac1n\#\{i:|w_i|>K\}
 \le 2B_0L\,\frac1{n^2}
       \#\{(s,j):|p_s-p_j|\le4/(K\delta)\}.
\end{equation}
Weak convergence of the product point measures bounds the limsup
on the right by the mass of this closed distance neighbourhood
under $(\xi(dx)\,dY)^{\otimes2}$. As $K\to\infty$, that mass
tends to zero because the spatial law has no atoms.
\end{proof}

Since the positions lie in a compact set, we can pass to a joint
subsequential limit. Disintegrating as in Section~\ref{sec:det} gives
\begin{equation}\label{eq:joint}
 \frac1n\sum_i\delta_{(X_i,Y_i,w_i)}
 \weak \mu(dx,dY,dw)=\xi(dx)\,dY\,\nu_{x,Y}(dw).
\end{equation}

We fix a measurable version of the probability kernel $\nu_{x,Y}$
and give it an arbitrary probability value on the exceptional null set.

\begin{lemma}\label{lem:nonprojectivelimit}
The measure $\mu$ is not supported on the graph of a projective field.
\end{lemma}
\begin{proof}
Otherwise the open set $\{|w-W(x,Y)|<1\}$ has full limiting
mass. The open-set inequality would imply
$n^{-1}\#\{i:|w_i-W(p_i)|<1\}\to1$, whereas
\eqref{eq:quant} bounds its limsup by $1-\eta$.
\end{proof}

\section{The sweep in the normalized coordinates}\label{sec:secondsweep}

Repeat the sweep using the actual abscissas $X_i$ in place of
ranks. For a diffuse probability $\lambda$ on $[0,1]$, put
\[
 \vx_x=(1,x)^T,\qquad
 A_\lambda=\int\vx_x\vx_x^T\,d\lambda(x),\qquad A=A_\xi.
\]
The matrix $A_\lambda$ is positive definite, since a nonzero
affine function cannot vanish $\lambda$-almost everywhere. In fact
$\det A_\lambda$ is the variance of $x$ under $\lambda$.
Use steps $\vx_{X_i}/n$, with the same notation for the new
polygon, pair locations and functions $F_{n,f}$. The tiling,
error bounds and gradient formula \eqref{eq:grad} hold with
$x=X_i<y=X_j$.

\subsection{Lines and their positions}

A parameter $p=(a,c)^T$ represents the halfplane $Y<a+cX$. Define
\[
 \mathcal O=\{p:0<a+cx<1\text{ for every }x\in[0,1]\},
 \qquad \Phi(p)=\int\vx_x[a+cx]_0^1\,d\xi(x),
\]
where the brackets denote truncation to $[0,1]$. The vector
$\Phi(p)$ records the mass below the line and its first moment
in $x$ for the limiting point measure.

\begin{lemma}\label{lem:cutparameter}
If $p_n\to p$, the prefix vector of the halfplane with parameter
$p_n$ converges to $\Phi(p)$. For $p\in\mathcal O$, one has
$\Phi(p)=Ap$, with no other preimage in $\R^2$. Every closed
square in $A\mathcal O$, together with a small neighbourhood,
lies in $Z_n$ for all sufficiently large $n$.
\end{lemma}
\begin{proof}
For a fixed line this follows from \eqref{eq:joint}, since the
limiting point measure gives the line mass zero. As $p_n\to p$,
the two membership indicators can differ inside the unit square
only in a shrinking band about this fixed line. Closed bands of
arbitrarily small limiting mass bound the error for both components. Strict prefixes are path vertices,
including at ties. For $p\in\mathcal O$, truncation is absent,
so $\Phi(p)=Ap$. Writing $l_p(x)=a+cx$, we have
\[
 (p'-p)\cdot(\Phi(p')-\Phi(p))
 =\int(l_{p'}-l_p)([l_{p'}]_0^1-l_p)\,d\xi.
\]
Because $0<l_p<1$, the integrand is positive wherever the two
heights differ. If $p'\ne p$, they agree at at most one point,
of $\xi$-measure zero. Thus the integral is positive.
Finally, approximate the corners of a slightly larger square
by prefix vertices and use convexity of $Z_n$.
\end{proof}

\subsection{The limiting pair measure}

For marked endpoints $b=(x,w)$ and $b'=(y,w')$, write
\[
 \Lambda_p(db)=\xi(dx)\nu_{x,a+cx}(dw).
\]
For fixed $x,c$, the substitution $Y=a+cx$ is a translation
of $a$. Fubini's theorem thus makes $\Lambda_p$ independent of
the chosen kernel version for almost every $p\in\mathcal O$.

\begin{lemma}\label{lem:pairlaw}
The measure placing mass $n^{-2}$ at
$(q_{ij},(X_i,w_i),(X_j,w_j))$ for $X_i<X_j$ converges on
$A\mathcal O$ to
\begin{equation}\label{eq:macrolaw}
 dq\,\mathcal P_q(db,db'),\qquad
 \mathcal P_q(db,db')=
 \ind_{x<y}\frac{y-x}{\det A}
 \Lambda_{A^{-1}q}(db)\Lambda_{A^{-1}q}(db').
\end{equation}
Convergence also holds on every closed square in $A\mathcal O$.
\end{lemma}
\begin{proof}
The empirical measure on ordered endpoints is the product of the
empirical laws in \eqref{eq:joint}, restricted to $X_i<X_j$.
It converges off $x=y$, and the omitted small-gap part tends to
zero by diffuseness of $\xi$. There the joining line depends
continuously on its endpoints, and its prefix tends to
$\Phi(p)$ by Lemma~\ref{lem:cutparameter}. Applying this on
compact sets off the diagonal identifies the joint limit with
the pair locations included.

For fixed $x<y$, substitute
\[
 (Y,Y')=(a+cx,a+cy),\qquad dY\,dY'=(y-x)\,da\,dc.
\]
A position in $A\mathcal O$ has a unique parameter
$p\in\mathcal O$. Hence $q=Ap$ and
$dq=\det A\,da\,dc$. The endpoint velocities have the product
conditional law, giving \eqref{eq:macrolaw}. Its spatial density
also gives zero mass to square boundaries.
\end{proof}

In particular,
\[
 \int_{x<y}(y-x)^2\,d\xi(x)d\xi(y)=\operatorname{Var}_\xi(x)=\det A,
 \qquad \int(y-x)\,d\mathcal P_q=1.
\]
The mean intensity $\mathcal P_q$ does not determine which pairs
occur together in a small region of the tiling.

\section{A stationary local limit}\label{sec:local}

Each tile has diameter of order $1/n$. We magnify the tiling by
$n$ about a random centre and let $n\to\infty$ on fixed bounded
regions. We then let the observation radius $R\to\infty$ in the
resulting stationary process, keeping the abscissas and velocities
attached to each pair.

\subsection{The local process}

Fix a closed square $Q\subset A\mathcal O$ of positive area,
choose $q_n$ uniformly in $Q$, and use the coordinate
$z=n(q'-q_n)$. Let $\mathsf M_n$ put one mark at
\[
 z_{ij}=n(q_{ij}-q_n)
\]
for each pair $i,j$, carrying the endpoint data
$b_i=(X_i,w_i),b_j=(X_j,w_j)$ in increasing abscissa order.
Compactify each velocity coordinate to $[-\infty,\infty]$.
Also retain the blocked-pair submeasure $\mathsf H_n$ and the
measure $\mathsf T_n$ obtained by choosing one blocker per
blocked pair. These two measures carry only abscissa marks.
Every mark has unit mass and the position of its outer pair.
After forgetting velocities in $\mathsf M_n$, we have exactly
the projection inequalities \eqref{eq:projections}. We fix the
choices of blockers and all resolutions of ties before sampling
$q_n$.

For $f\in\mathcal D$, put
\[
 U_{n,f}(z)=n\bigl(F_{n,f}(q_n+z/n)-F_{n,f}(q_n)\bigr).
\]
Extend $F_{n,f}$ outside $Z_n$ by nearest-point projection.
The potentials vanish at zero and have the Lipschitz bounds
of Section~\ref{sec:det}. Since $Q\subset A\mathcal O$, every
fixed bounded region eventually lies inside the rescaled tiling.

For any deterministic list of pairs $\mathcal L_n$ and bounded
Borel set $E\subset\R^2$,
\begin{equation}\label{eq:moment}
 \E\,\#\{ij\in\mathcal L_n:z_{ij}\in E\}
 \le \frac{|E|\,|\mathcal L_n|}{|Q|\,n^2}.
\end{equation}
Indeed, each condition $z_{ij}\in E$ restricts the centre to
area at most $|E|/n^2$. There are at most $n^2/2$ pairs, so
the expected counts on bounded regions are uniformly bounded.
Markov's inequality on an exhaustion by compact squares gives
count bounds with arbitrarily small total exceptional probability.
The underlying spaces are products of $\R^2$ with compact metric
mark spaces. The spaces of locally finite measures are Polish
in the vague topology, and the count bounds give relative
compactness \cite[Theorem~A2.3]{Kallenberg}. A vague limit of
counting measures is again a counting measure, allowing
multiplicity. Indeed, on each relatively compact open ball
whose boundary is null for the limit, its mass is an integer
by convergence. Shrinking such balls around any support point
shows that its mass is at least one and integral. Local finiteness
then leaves only finitely many support points in each compact set.

The potentials are tight in the topology of locally uniform
convergence by Arzel\`a--Ascoli. Include $q_n$ in the joint law.
The product has only countably many factors, so it is Polish
and the joint laws are tight. By Prokhorov's theorem and the
Skorokhod representation theorem
\cite[Theorems~16.3 and~4.30]{Kallenberg}, we may pass to a
subsequence and realize joint convergence almost surely on one
probability space. Denote the limits by
\[
 \mathsf M,\quad\mathsf H,\quad\mathsf T,\quad
 (U_f)_{f\in\mathcal D},\quad q.
\]
In particular $q$ is uniform on $Q$. At each finite stage the
measures and potentials are Borel functions of the centre alone,
because the configuration and all the choices above are fixed.
The joint law is concentrated on the graph of this function.
This remains true in the representation, simultaneously for all
stages. We can therefore use the original finite configurations
at the realized centres later in the proof.

\subsection{Translation invariance and intensity}

Translation by $-h$, with potentials replaced by
$U_{n,f}(z+h)-U_{n,f}(h)$, gives the process centred at
$q_n+h/n$, except that its recorded centre remains $q_n$.
The uniform laws on $Q$ and $Q+h/n$ differ in total variation
by $O_h(1/n)$, and the change in recorded centre also vanishes.
Translation and recentering are continuous, so the limiting
law is invariant under every $h\in\R^2$, with $q$ fixed.
On its canonical space let $\tau_h$ denote translation, and
let $\Inv$ be the invariant $\sigma$-field of the translations
$\tau_{(1,0)},\tau_{(0,1)}$. In particular, $q$ is $\Inv$-measurable.

\begin{lemma}\label{lem:noloss}
The conditional mean of $\mathsf M$ given $q$ is
$dz\,\mathcal P_q(db,db')$.
Almost surely, every limiting pair mark has finite velocities,
strictly ordered abscissas, and both abscissas in the two-sided
support of $\xi$. Here $x$ is a two-sided support point if
$\xi((x-\delta,x))$ and $\xi((x,x+\delta))$ are positive for
all $\delta>0$. The limiting triple marks have strictly
ordered abscissas. After a further subsequence, every fixed
bounded region eventually contains no deleted-edge marks.
\end{lemma}

\begin{proof}
For continuous tests $\psi,f,\chi$ on the spatial plane, compact
mark space and $Q$, respectively, with $\psi$ compactly supported,
integration over the centre gives
\[
 \E\!\left[\chi(q_n)\int\psi(z)f(b,b')\,d\mathsf M_n\right]
 =\frac1{|Q|n^2}\sum_{i<j}f(b_i,b_j)
   \int\psi(z)(\ind_Q\chi)(q_{ij}-z/n)\,dz.
\]
By \eqref{eq:macrolaw}, this tends to
\[
 \frac{\int\psi}{|Q|}
 \int_Q\chi(q)\int f\,d\mathcal P_q\,dq.
\]
To handle $\partial Q$, remove a thin band of vanishing limiting
mass and use uniform continuity on the remainder.

Passing from almost sure convergence to means requires uniform
integrability. Fix $\delta>0$. The marks in a bounded region
with $y-x\ge\delta$ have a deterministic count bound $C_\delta$.
Their rescaled tiles have disjoint interiors, area at least $\delta$,
and lie in a fixed enlargement of the region by \eqref{eq:disttile}. For the other pairs, \eqref{eq:moment}
and \eqref{eq:joint} bound the limsup expected count by a
constant times
\[
 (\xi\otimes\xi)\{|x-y|\le\delta\}\longrightarrow0
 \qquad(\delta\downarrow0).
\]
Indeed, if $X_n$ is the count in this region and $Y_{n,\delta}$
the count of pairs of gap less than $\delta$, then
$X_n\le C_\delta+Y_{n,\delta}$. For $K>2C_\delta$ we have
$X_n\ind_{\{X_n>K\}}\le2Y_{n,\delta}$. This proves uniform
integrability, since finitely many initial counts are bounded.
The same holds for the tested integrals. Taking expectations in
the coupled limit is now justified, and a countable determining
family of product tests identifies the conditional mean.

Its endpoint marginals have finite velocities and abscissas
absolutely continuous with respect to $\xi$, and give zero
mass to equal abscissas. The support points of a diffuse measure
that are not two-sided lie among the countably many endpoints
of complementary intervals and the extremes of the support.
An exhaustion of the spatial plane now proves the pair assertions.
The projection inequalities \eqref{eq:projections} pass to the
limit, since projected marks retain their locations and the
mark spaces are compact. They exclude equal adjacent abscissas
in every limiting triple.

Finally, there are at most $n\Delta/2$ deleted edges. Choose a
deterministic subsequence for which \eqref{eq:moment} bounds
their expected count in $[-j,j]^2$ at stage $j$ by $2^{-j}$.
Markov's inequality and Borel--Cantelli give their eventual
absence from every bounded region.
\end{proof}

\section{Spatial averages and their intensity}\label{sec:averaging}

The process need not be ergodic. Define its conditional intensity
on endpoint pairs by
\[
 \widehat P=\E[\mathsf M([0,1)^2,\,\cdot\,)\mid\Inv],
\]
and let $P$ be its abscissa projection. Define $H,T$ similarly.
For example, take conditional expectations against a countable
dense rational vector space of continuous mark tests containing $1$.
Off one null set this gives a positive linear functional bounded
in norm by the conditional total count, finite by
Lemma~\ref{lem:noloss}. Continuous extension and the representation
theorem for positive functionals give the indicated random measures.
The tower property gives
\begin{equation}\label{eq:meancomponent}
 \E[\widehat P\mid q]=\mathcal P_q
\end{equation}
since $q$ is $\Inv$-measurable and the cell has area one. Put
\[
 G_f=\E\!\left[
 \left.\int_{[0,1)^2}\nabla U_f(z)\,dz\right|\Inv\right].
\]
These cell integrals are bounded because $U_f$ is Lipschitz.
They are measurable, for one can integrate each partial derivative
by taking the difference of the boundary values on opposite faces.

\begin{lemma}\label{lem:averaging}
There is a deterministic sequence of integers $R\to\infty$
such that, almost surely,
\begin{align}
 R^{-2}\mathsf M(R\,\cdot\,,db,db')
 &\xrightarrow{\mathrm{vague}} dz\,\widehat P(db,db'),\label{eq:ave}\\
 U_f(Rz)/R&\longrightarrow G_f\cdot z
 \qquad(f\in\mathcal D).\label{eq:pot}
\end{align}
The notation on the left of \eqref{eq:ave} means that a spatial
set $E$ receives $R^{-2}$ times the count in $RE$, with marks
unchanged. This convergence also holds for
$\mathsf H,\mathsf T$ with intensities $H,T$.
The second is locally uniform.
\end{lemma}

\begin{proof}
For an integrable cell observable $Z$ and integer sites $A_R$
in a dilated rectangle of positive area, the mean ergodic
argument gives
\[
 |A_R|^{-1}\sum_{h\in A_R}Z\circ\tau_h
 \longrightarrow\E[Z\mid\Inv]\quad\text{in }L^1.
\]
We include the argument for two generators. See also~\cite{Walters}.
In $L^2$, the invariant subspace is the orthogonal complement
of the closed span of $g-g\circ\tau_b$, $b\in\{(1,0),(0,1)\}$.
The averages are contractions, fix invariant functions, and
send each such difference to zero in $L^2$. Indeed, telescoping
leaves at most $|A_R\mathbin\triangle(A_R+b)|=O(R)$ terms
out of order $R^2$. The limiting orthogonal projection is
conditional expectation onto $\Inv$. Truncation
and $L^1$ contractivity extend the conclusion to integrable $Z$.

Apply this to cell counts against a countable dense family of
mark tests, including the constant one, and to the cell
integrals of $\nabla U_f$. The $O(R)$ incomplete boundary
cells contribute $o(R^2)$ in $L^1$, by stationarity. Cell
boundaries almost surely carry no marks by
Lemma~\ref{lem:noloss}. A diagonal subsequence with summable
error probabilities gives simultaneous almost sure convergence
for these tests and all rational rectangles. The constant test
bounds the normalized counts on compact sets. Approximation by
rectangle step functions yields \eqref{eq:ave} for all three
measures.

The same argument gives distributional convergence of
$\nabla(U_f(R\,\cdot\,)/R)$ to $G_f$. The functions have a
common Lipschitz bound and vanish at zero. Every locally
uniform subsequential limit therefore has gradient $G_f$ and
equals $G_f\cdot z$. Arzel\`a--Ascoli proves \eqref{eq:pot}.
\end{proof}

\subsection{The lower bound for blocked pairs}

Conditional expectation preserves
\[
 T_{xy}=H\le P,\qquad T_{xz},T_{zy}\le LP,
\]
where $z$ is the middle abscissa.

\begin{lemma}\label{lem:microhidden}
Almost surely, $H\ge B_0^{-1}P$.
\end{lemma}

\begin{proof}
Fix separated ordered rational intervals $I<J$ and a
nonnegative compactly supported Lipschitz function $\psi$ on
the spatial plane with $\int\psi=1$.

For each $i$ with $X_i\in I$ take the partners in $J$ and
use the slope groups of Lemma~\ref{lem:sweep-sector} with weights
\[
 s_r=\psi\bigl(n(q_r-q_n)/R\bigr).
\]
Here $q_r$ is the common position of group $r$ in the unscaled
tiling. All such partners lie to the right of $i$.

A terminal weight has expectation $O(R^2/n^2)$ by
\eqref{eq:moment}, using one pair of the group.
For consecutive positions at distance $d=|q_{r+1}-q_r|$,
the Lipschitz bound gives $|s_{r+1}-s_r|\le
\operatorname{Lip}(\psi)nd/R$. This difference is zero unless
one of the two scaled positions meets the support of $\psi$,
an event of probability $O(R^2/n^2)$. Hence
\[
 \E\sum_{r<m}|s_{r+1}-s_r|
 \le C\frac{R}{n}\sum_{r<m}|q_{r+1}-q_r|
 \le 2\sqrt2 C\frac{R}{n}
\]
by \eqref{eq:variation}, with $C$ depending only on $\psi,Q$.

Forgetting velocities in $\mathsf M_n$, put
\[
 Z_{n,R}=R^{-2}\int\psi(z/R)\ind_{I\times J}(x,y)
       \left(B_0^{-1}\,d\mathsf M_n-d\mathsf H_n\right).
\]
Summing \eqref{eq:weighted} over at most $n$ choices of $i$ gives
a nonnegative upper bound on $R^2 Z_{n,R}$. Thus
\[
 \E (Z_{n,R})_+
 \le \frac{C' n}{R^2}
       \left(\frac{R^2}{n^2}+\frac{R}{n}\right)
 = C'\left(\frac1n+\frac1R\right).
\]
First take $n\to\infty$ at fixed $R$. Vague convergence gives
the corresponding integral for $\mathsf M,\mathsf H$, since
the interval boundaries are null by Lemma~\ref{lem:noloss}.
Next let $R\to\infty$ along Lemma~\ref{lem:averaging}.
The integral tends to $B_0^{-1}P(I\times J)-H(I\times J)$.
The fixed boundaries are null also for the conditional measures,
by \eqref{eq:meancomponent} and diffuseness of $\xi$.
Fatou's lemma at each limit shows that the positive part of
the last difference has expectation zero. The conclusion holds
simultaneously for all separated rational rectangles. These
rectangles generate the region $x<y$, and the diagonal is null,
proving the assertion.
\end{proof}

\subsection{Identifying the abscissa intensity}

Equation~\eqref{eq:meancomponent} gives the average over invariant
components. The order of cuts and a second moment argument
determine the abscissa intensity in almost every component.

\begin{lemma}\label{lem:invariant}
Almost surely,
\begin{equation}\label{eq:invariant}
 \begin{gathered}
 G_f=A^{-1}\int f(x)\vx_x\,d\xi(x)
       \qquad(f\in\mathcal D),\\
 P(dx,dy)=\ind_{x<y}\frac{y-x}{\det A}\,\xi(dx)\xi(dy).
 \end{gathered}
\end{equation}
\end{lemma}

\begin{proof}
\emph{Determinant identities.}
The calculation of Lemma~\ref{lem:det} gives
\begin{align*}
 G_f&=\int_{x<y}
 \bigl(yf(x)-xf(y),\,f(y)-f(x)\bigr)\,dP(x,y)
       =\int f\,dD,\\
 \det(G_f,G_g)&=\int_{x<y}
       \bigl(f(x)g(y)-f(y)g(x)\bigr)\,dP(x,y),
\end{align*}
where the first identity defines $D$. To justify passage to
the limit, test the gradients and Jacobian of
$U_{n,f}(R\,\cdot\,)/R,U_{n,g}(R\,\cdot\,)/R$ against a
smooth compactly supported spatial function of integral one.
A tile has area $(y-x)/R^2$ and lies within $O_L(1/R)$ of
its mark divided by $R$. Replacing the test by its value at
the scaled mark gives the displayed integrals with $P$ replaced by
$R^{-2}\int \psi(z/R)\,\mathsf M_n(dz,\,\cdot\,)$ projected to
abscissas, where $\psi$ is the test. The area cancels $y-x$ in
each integrand and the oscillation of $\psi$ on the tile relative
to its mark is $O_L(1/R)$. The total error is at most
\[
 C R^{-3}\mathsf M_n\{|z|\le CR\},\qquad R\ge1.
\]
First let $n\to\infty$ at fixed $R$, using the weak
continuity of the Jacobian from Lemma~\ref{lem:det}. The
limsup count is bounded by the limiting count in a larger
box, which is $O(R^2)$ along \eqref{eq:ave}. Then
\eqref{eq:ave}--\eqref{eq:pot} and the same weak continuity
allow $R\to\infty$, with vanishing error. Countability makes
the identities simultaneous.

As in Lemma~\ref{lem:det}, product tests yield
\[
 dP(x,y)=\det(dD(x),dD(y))\quad(x<y),\qquad
 \int dD(x)\vx_x^T=I_2.
\]
The second identity uses the exact coordinate potentials.
In particular, $\int(y-x)\,dP=1$. The projection bounds
and Lemma~\ref{lem:microhidden} give \eqref{eq:cond}, so
Lemma~\ref{lem:noatom} makes $\rho=|D|$ diffuse. Write $D=g\rho$.

\smallskip
\noindent\emph{Actual cuts.}
Fix an outcome satisfying these conclusions. Choose a tile
containing $q_n+z/n$ and move its original line slightly
downwards, preserving its strict prefix and avoiding all
points. Let $C_n(z)$ be the set of labels below this cut,
and put $N_f(C)=\sum_{i\in C}f(X_i)$. For each compact $K\subset\R^2$ and each
$f\in\mathcal D$,
\begin{equation}\label{eq:counts}
 \lim_{R\to\infty}\limsup_{n\to\infty}\sup_{z\in K}
 \left|\frac{N_f(C_n(Rz))-N_f(C_n(0))}{R}
                  -G_f\cdot z\right|=0.
\end{equation}
Indeed, for fixed $R$ and large $n$, the fraction differs from
$U_{n,f}(Rz)/R$ by at most $2L\|f\|_\infty/R$, uniformly on $K$.
First $U_{n,f}$ tends to $U_f$ locally uniformly, and then
\eqref{eq:pot} applies. We can also use the strict prefix of any
pair's joining line in the first count when $z=z_{ij}/R\in K$.
Its prefix vector is exactly the path vertex $q_{ij}$, where
the interpolated sum is exact. This last assertion is uniform
over all such pairs.

\smallskip
\noindent\emph{Three abscissas.}
Apply Lemma~\ref{lem:directions} to $D,P,T$. Use the values
$x_1<x_2<x_3$ and the vectors $w_{uv}$ of \eqref{eq:directions}.
For each successive averaging scale $R_j$, use the lines defining
$C_n(R_j w_{uv})$. Take a diagonal $n=n_j$ so late that the
fractions in \eqref{eq:counts} converge to $G_f\cdot w_{uv}$ for
each fixed $f$ and rational pair. This is possible by first
making the error in the inner limsup small for the first $j$
tests and positions, passing to a subsequence of the $R_j$ if
necessary, and then choosing $n_j$. As before, only finitely
many lines need be chosen at each stage.

The comparisons of Step~2 of Proposition~\ref{prop:product_normalization}
now apply with actual abscissas in place of ranks. In detail, for
any typical $x$ with $g(x)\cdot(w'-w)>0$, two positive count
differences supported on opposite sides of $x$ force the second
cut to be strictly higher at $x$. This holds for every fixed
parameter difference, including when $x$ lies outside $[x_1,x_3]$.
All tests belong to the same countable family $\mathcal D$.

Use Lemma~\ref{lem:three_columns} with the three fixed abscissas
$x_1,x_2,x_3$. Subtract the baseline cut and divide heights by the
positive middle increment $h_j$ in that lemma. Put
$\gamma=(x_2-x_1)/(x_3-x_1)$. The limiting height at any $x$,
by affine interpolation or extrapolation, is
\[
 \frac{x_3-x}{x_3-x_1}\frac{u}{2(1-\gamma)}
 +\frac{x-x_1}{x_3-x_1}\frac{v}{2\gamma}
 =\vx_x^T C w_{uv}.
\]
Here $C$ is invertible because the evaluations at $x_1,x_3$
are independent linear forms in $w_{uv}$. The comparisons imply
that $g(x)\cdot w_{uv}$ and $\vx_x^TCw_{uv}$ cannot have
opposite strict signs. If $g(x)$ were not a positive multiple
of $C^T\vx_x$, the two nonzero linear forms would have opposite
strict signs on an open set. By \eqref{eq:directions} the vectors
$w_{uv}$ are dense in the plane, a contradiction. Thus the
proportionality holds for $\rho$-almost every $x$.

Absorb this multiplier into $\rho$ and normalize to a diffuse
probability $m$. The measure before normalization is finite
because $|C^T\vx_x|$ is bounded away from zero. We obtain
$dD(x)=K\vx_x\,dm(x)$ for an invertible matrix $K$.
The moment identity gives $KA_m=I_2$, whence
\[
 dD(x)=A_m^{-1}\vx_x\,dm(x),\qquad
 dP(x,y)=\ind_{x<y}\frac{y-x}{\det A_m}\,dm(x)dm(y).
\]
Here $\det A_m>0$ by diffuseness.

\smallskip
\noindent\emph{A weighted second moment.}
The probability $m$ can be recovered from $P$ alone. Divide $P$ by
$y-x$, add its transpose, and normalize the first marginal
of the resulting measure $m\otimes m/\det A_m$.
Thus $m$ is $\Inv$-measurable even though the choice of
columns was made for one realization. Equation~\eqref{eq:meancomponent}
gives
\begin{equation}\label{eq:squares}
 \E\left[\left.\frac{m\otimes m}{\det A_m}\right|q\right]
       =\frac{\xi\otimes\xi}{\det A}.
\end{equation}
For the division, first restrict to $y-x\ge\varepsilon$,
then exhaust $x<y$ and add the transpose. Both product
measures have null diagonal, and the abscissa projection in
\eqref{eq:macrolaw} is
$\ind_{x<y}(y-x)\xi\otimes\xi/\det A$.

The constant test proves integrability of $(\det A_m)^{-1}$.
For continuous $f$, testing \eqref{eq:squares} with
$(f-\int f\,d\xi)^{\otimes2}$ gives zero conditional mean for
\[
 \frac{\bigl(\int f\,dm-\int f\,d\xi\bigr)^2}{\det A_m}.
\]
This quantity is nonnegative, so it vanishes almost surely.
A countable determining family gives $m=\xi$ and proves
\eqref{eq:invariant}.
\end{proof}

\section{Finite restrictions and transverse velocities}\label{sec:trans}

Fix $p=A^{-1}q=(a,c)^T$ and put
$u_c(w)=w^{(2)}-cw^{(1)}$. This is the scalar product of $w$
with the normal $(-c,1)$ to the line $Y=a+cx$. We shall apply Lemma~\ref{lem:lift} to finite
restrictions chosen using the limiting counts. This requires
retaining every original blocker and preventing its collapse
onto an endpoint.

\begin{proposition}\label{prop:trans}
For Lebesgue-almost every $p\in\mathcal O$ there are
$\alpha,\beta\in\R$ such that
\begin{equation}\label{eq:trans}
 u_c(w)=\alpha+\beta x
 \quad\text{for }\Lambda_p\text{-almost every }(x,w).
\end{equation}
\end{proposition}

We divide a finite restriction into upper and lower subsets and
separate their limiting transverse coordinates by an affine line.
In Section~\ref{sec:affine} we sample endpoints on the two sides
by counting pairs in two disks of the tiling. The two samples
have the same limiting distribution after normalization, forcing
it onto the separating line.

\subsection{Comparing the actual cuts}

Fix a realization satisfying Sections~\ref{sec:local}
and~\ref{sec:averaging}. For $h(x)=h_0+h_1x$, put
$d_h=A(h_0,h_1)^T$. By \eqref{eq:invariant} and symmetry of $A$,
\begin{equation}\label{eq:actual}
 G_f\cdot d_h=\int f(x)h(x)\,d\xi(x)
 \qquad(f\in\mathcal D).
\end{equation}

If replacing one cut by another increases the counts for two
nonnegative tests supported on opposite sides of an interval, each support
contains a point below the second line but not the first.
The second line is therefore strictly higher throughout the
interval. If the limiting gains are bounded below by a positive
constant, \eqref{eq:counts} gives this comparison uniformly on
bounded sets of spatial parameters for large fixed $R$ and then
all sufficiently large $n$. Here and in Section~\ref{sec:affine},
$R$ runs through the averaging sequence.

\begin{lemma}\label{lem:bounded-cuts}
For $z,z'$ in a fixed bounded region,
$|C_n(z)\mathbin{\triangle}C_n(z')|$ is bounded as $n\to\infty$.
Every subsequential limit of the abscissa and velocity of a
label in this difference is endpoint data of a limiting pair
mark. Its velocity is finite and its abscissa is a two-sided
support point of $\xi$.

For every converging sequence of pair marks in a bounded
region, the limiting abscissas are distinct, and the original
joining lines have slope and intercept tending to $c,a$.
\end{lemma}

\begin{proof}
Join the prefix vertices of the two cuts by a segment. They
are within $O_L(1)$ of $z,z'$ in scaled coordinates. For a
label in their symmetric difference, assign each path vertex
the indicator that its prefix contains this label, and
interpolate affinely over the tiles. This continuous function changes by one along the
segment. On a tile omitting the label, all vertex values
agree. Hence the segment meets some tile whose defining pair
contains that label. By \eqref{eq:disttile} all these marks lie in a fixed
enlargement of the region. There are at most
twice as many differing labels as marks there, and vague
convergence bounds the count by a compactly supported test
equal to one on that region.

Compactness of the spatial and compactified mark coordinates
lets every limiting label datum be obtained from a converging
associated pair mark. Such a limit is a mark of $\mathsf M$,
since each compact neighbourhood of it has limiting mass at
least one by the closed-set inequality. Lemma~\ref{lem:noloss} gives finite
velocities and distinct abscissas in the two-sided support of $\xi$.

For a converging pair, the distinct limiting abscissas and
unit-square coordinates bound its joining slope and intercept.
If $p'$ is a subsequential limit of these parameters, then
$q_{ij}=q_n+O(n^{-1})\to q$ and convergence of strict prefixes
gives $\Phi(p')=q$. Lemma~\ref{lem:cutparameter} makes this
preimage unique, so $p'=A^{-1}q=(a,c)^T$.
\end{proof}

\subsection{Choosing a finite restriction}

Choose a closed interval $J\subset(0,1)$ with $\xi(J)>0$ and
positive mass on each side. For large fixed averaging scale
$R$, take
\[
 C_n^-=C_n(-Rd_1),\qquad C_n^0=C_n(0),\qquad
 C_n^+=C_n(Rd_1),
\]
with respective heights $\ell_n^-,\ell_n^0,\ell_n^+$. The
subscript in $d_1$ denotes the constant function $1$. Tests in the two outside
margins of $J$, together with \eqref{eq:counts} and
\eqref{eq:actual}, give $\ell_n^-<\ell_n^0<\ell_n^+$ on $J$
for all sufficiently large $n$.

Retain the convex restriction
\[
 S_n=\{p_i:X_i\in J,\quad
               \ell_n^-(X_i)<Y_i<\ell_n^+(X_i)\}.
\]
Divide it into lower and upper subsets according as
$Y_i<\ell_n^0(X_i)$ or $Y_i>\ell_n^0(X_i)$.
The middle cut avoids all points, and
Lemma~\ref{lem:bounded-cuts} bounds $|S_n|$ for fixed $R$.

The number of distinct limiting abscissas can nevertheless
be made arbitrarily large by choosing $R$ first. For any
integer $m$, diffuseness supplies $m$ nonnegative tests in
$\mathcal D$ with positive integrals and separated compact
supports inside $J$. Equations \eqref{eq:counts} and
\eqref{eq:actual} give a positive gain between the outer cuts
on every support for large fixed $R$ and then large $n$.
Each support therefore contains a retained point. Choose
$m$ at least the threshold in Lemma~\ref{lem:lift}, at least
two, and greater than $L$.

Fix such an $R$. Pass to a subsequence with $|S_n|=m_R$
constant and label points in increasing true abscissa order.
There are finitely many incidences, blocker lists, deleted
and surviving edges, and upper or lower memberships on $m_R$
labels. Pass further so all these data are fixed. Lemma~\ref{lem:bounded-cuts} then
allows a common subsequence with
\[
 X_i\longrightarrow x_i,\qquad w_i\longrightarrow w_i^*
 \qquad(1\le i\le m_R).
\]
Write $I_R^-,I_R^+$ for the lower and upper index sets.
The limiting abscissas may repeat. The disjoint compact
supports chosen above ensure that at least $m$ distinct
abscissas remain.

\subsection{Keeping every blocker}

Lemma~\ref{lem:bounded-cuts} places each label of $S_n$ on
some pair whose mark stays in a bounded region. To control the
blockers we need a bound on the position of the pair formed
by two prescribed labels. Its joining line could in principle
pass far outside the two cuts beyond the interval between
the labels.

\begin{lemma}\label{lem:bracket}
For each pair of the restriction with $x_i<x_j$, the scaled
position $z_{ij}$ remains bounded. The pair is eventually
undeleted, and every original blocker has strictly intermediate
limiting abscissa.
\end{lemma}

\begin{proof}
Let $C_n^{ij}$ be the strict prefix of the line through $p_i,p_j$.
On $[X_i,X_j]$ this line lies between $\ell_n^-,\ell_n^+$
by affinity. Thus every label in
$C_n^{ij}\mathbin{\triangle}C_n^0$ with abscissa in this interval
belongs to $S_n$. There are at most $m_R$ such labels.

Choose nonnegative tests $f,g\in\mathcal D$ of positive
integral with separated ordered supports inside $(x_i,x_j)$.
They exist because the endpoints are two-sided support points.
The supports lie inside $(X_i,X_j)$ for all large $n$.
Take an affine $h$ positive on the first support and negative
on the second. Set
\[
 \delta=\min\left\{\int fh\,d\xi,\,-\int gh\,d\xi\right\}>0.
\]
Choose an auxiliary scale $S$ from the averaging sequence, after
fixing $R$ and the labelled subsequence of size $m_R$. Take $S$
so large that $S\delta/2>m_R\max\{\|f\|_\infty,\|g\|_\infty\}$
and that the errors in \eqref{eq:counts} for $f,g$ at $\pm d_h$
are less than $\delta/2$ for all sufficiently large $n$. Here
\eqref{eq:counts} is used at scale $S$.

Hold $S$ fixed from now on. By \eqref{eq:actual} the cut
$C_n(Sd_h)$ gains more than $m_R\|f\|_\infty$ in $f$-weight
and loses more than $m_R\|g\|_\infty$ in $g$-weight relative
to $C_n^0$. The changes from $C_n^0$ to $C_n^{ij}$ are at most
these bounds in absolute value, by the interior count. Thus
$C_n(Sd_h)$ also gains in $f$ and loses in $g$ relative to
$C_n^{ij}$. The cut $C_n(-Sd_h)$ gives the opposite comparisons.

The weighted comparisons supply height witnesses in the two
supports. An affine height difference with opposite signs
has its only zero between these witnesses. The two comparison
lines therefore strictly bracket the joining line on both
exterior rays outside $[X_i,X_j]$ (Figure~\ref{fig:brackets}).
Any exterior membership
difference between $C_n^{ij}$ and $C_n^0$ is consequently a difference
between $C_n^0$ and at least one comparison cut. This includes
points on the joining line because the brackets are strict.
Consequently
\[
 |C_n^{ij}\mathbin{\triangle}C_n^0|
 \le m_R + |C_n(Sd_h)\mathbin{\triangle}C_n^0|
       + |C_n(-Sd_h)\mathbin{\triangle}C_n^0|.
\]
The right side is bounded by Lemma~\ref{lem:bounded-cuts} for
this fixed $S$.

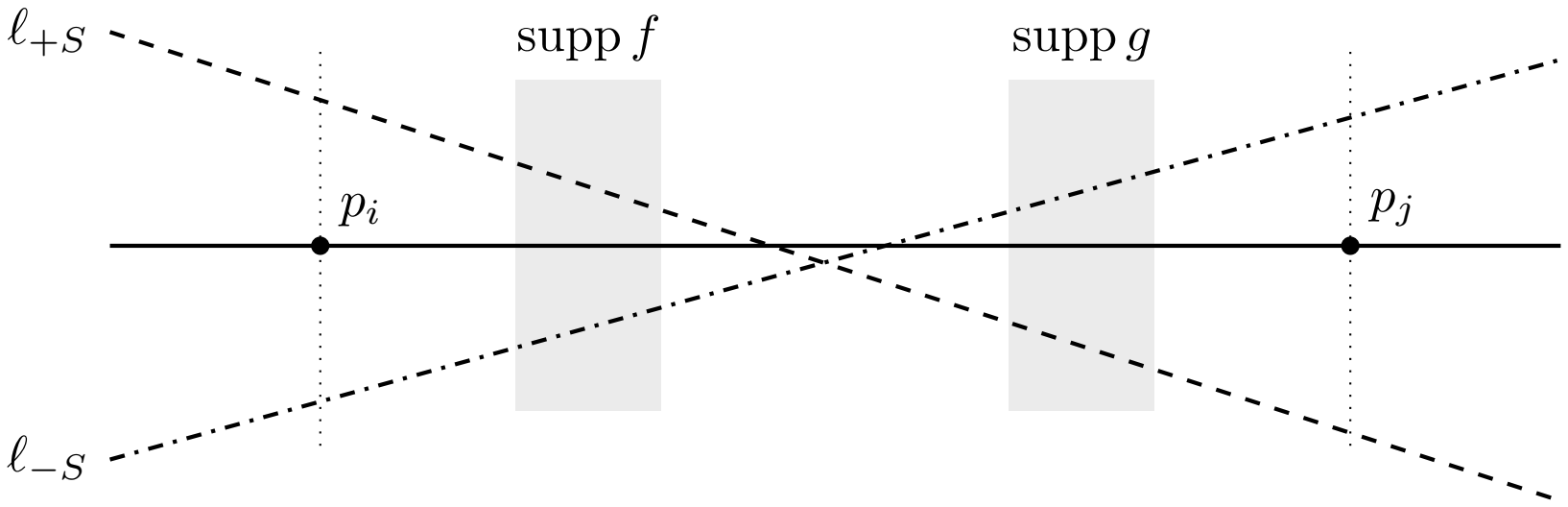
\begin{figure}[htbp]
\centering
\begin{tikzpicture}[x=1cm,y=.95cm,font=\small]
  \fill[black!8] (2.8,-1.2) rectangle (3.8,1.2);
  \fill[black!8] (6.2,-1.2) rectangle (7.2,1.2);
  \node[above] at (3.3,1.2) {$\spt f$};
  \node[above] at (6.7,1.2) {$\spt g$};
  \draw[thin,dotted] (1.45,-1.45)--(1.45,1.45);
  \draw[thin,dotted] (8.55,-1.45)--(8.55,1.45);
  \draw[thick] (0,0)--(10,0);
  \draw[thick,dashed] (0,1.55) node[left] {$\ell_{+S}$} --(10,-1.85);
  \draw[thick,dash dot] (0,-1.55) node[left] {$\ell_{-S}$} --(10,1.35);
  \fill (1.45,0) circle (1.8pt) node[above right] {$p_i$};
  \fill (8.55,0) circle (1.8pt) node[above right] {$p_j$};
\end{tikzpicture}
\caption{Subtract the joining height of $p_i,p_j$ from all heights.
The lines $\ell_{\pm S}$ of $C_n(\pm Sd_h)$ have opposite signs at
witnesses in the two shaded intervals. They bracket the joining
line to the left of $p_i$ and to the right of $p_j$.}
\label{fig:brackets}
\end{figure}

The scaled prefix difference is a signed sum of $(1,X_s)^T$
over these labels, each of norm at most $\sqrt2$.
The prefix of $C_n^0$ is within $O_L(1)$ of the centre, so
$z_{ij}$ is bounded. Lemma~\ref{lem:noloss} then excludes
deleted-edge marks.

We now use the measure of \emph{all pairs} $\mathsf M_n$.
Let $p_s$ be any original blocker of $p_i,p_j$, whether or not
it was chosen for $\mathsf T_n$. It belongs to $S_n$ by convexity.
The definition \eqref{eq:base} gives the exact identity
\[
 z_{is}=z_{ij}=z_{sj}.
\]
If its limiting abscissa coincided with an endpoint, a
subpair would converge, after a subsequence, to a diagonal
mark in a bounded region, contradicting
Lemma~\ref{lem:noloss}. All these conclusions hold
simultaneously, since the restriction has finitely many pairs
and blockers.
\end{proof}

\subsection{Repeated abscissas and the finite lift}

\begin{lemma}\label{lem:repeated-abscissas}
Each limiting abscissa occurs fewer than $B_0$ times in the
restriction.
\end{lemma}

\begin{proof}
Labels with one limiting abscissa form a consecutive group.
Every original blocker of a pair in the group belongs to
$S_n$ by convexity and has intermediate true abscissa, so
belongs to the same group. Its induced surviving graph is
therefore the surviving visibility graph of that original
subset.

There is an adjacent group because at least two limiting
abscissas occur. Every pair between the two groups is
undeleted by Lemma~\ref{lem:bracket} and visible, since a blocker
would belong to $S_n$ with strictly intermediate limiting
abscissa. If the first group had at least $B_0$ labels,
\eqref{eq:pred} would give a surviving $K_t$ there, and any
label of the adjacent group would complete a $K_{t+1}$.
\end{proof}

Put $u_i=u_c(w_i^*)$. For an original blocker $s$ of endpoints
with $x_i<x_j$, Lemmas~\ref{lem:bounded-cuts} and
\ref{lem:bracket} give joining slope tending to $c$ and
interpolation ratio tending to $(x_s-x_i)/(x_j-x_i)\in(0,1)$.
Indeed, if $c_{ij,n}$ is the actual joining slope, division
of \eqref{eq:flex} by $X_j-X_i$ gives
\[
 u_{c_{ij,n}}(w_s)=(1-\theta_n)u_{c_{ij,n}}(w_i)
                     +\theta_n u_{c_{ij,n}}(w_j),
 \qquad \theta_n=\frac{X_s-X_i}{X_j-X_i}.
\]
Passing to the limit gives
\[
 u_s=\frac{x_j-x_s}{x_j-x_i}u_i
             +\frac{x_s-x_i}{x_j-x_i}u_j.
\]
To apply the finite lift, we also need a noncollinear projection.

\begin{lemma}\label{lem:normalized-finite-lift}
There are $H_1,\ldots,H_{m_R}\in\R$ such that the $(x_i,H_i)$
are not all collinear and the labels $(x_i,H_i,u_i)$ satisfy
Lemma~\ref{lem:lift}. Consequently, for some $a_R,b_R,c_R$,
\begin{equation}\label{eq:plane}
 u_i=a_R+b_Rx_i+c_RH_i\qquad(1\le i\le m_R).
\end{equation}
\end{lemma}

\begin{proof}
Choose two labels with distinct limiting abscissas, let
$\ell_n$ be their joining height, and set
\[
 H_{i,n}=\frac{Y_i-\ell_n(X_i)}
                 {\max_{1\le j\le m_R}|Y_j-\ell_n(X_j)|}.
\]
The denominator is positive since $m_R>L$. Pass to a common
subsequence with $H_{i,n}\to H_i$. The two chosen heights
are zero, while some limiting height has absolute value one.
Thus the $(x_i,H_i)$ span the plane.

This common affine change preserves every blocker ratio.
For distinct limiting abscissas the limiting ratio lies in
$(0,1)$, and both $H$ and $u$ interpolate with it, giving a
blocker on the open lifted segment. For equal abscissas,
pass further so that all the finitely many ratios converge
in $[0,1]$. The projected blocker remains on the closed
segment. Lemmas~\ref{lem:repeated-abscissas} and
\ref{lem:bracket} give the multiplicity and deletion bounds.
The choice of $m\le m_R$ meets the size threshold, so
Lemma~\ref{lem:lift} gives \eqref{eq:plane}.
\end{proof}

\begin{lemma}\label{lem:affine-separator}
There is an affine functional
\begin{equation}\label{eq:separate}
 \Psi_R(x,u)=s_R+t_Rx+v_Ru,
 \qquad s_R^2+t_R^2+v_R^2=1,
\end{equation}
nonpositive at $(x_i,u_i)$ for $i\in I_R^-$ and nonnegative
there for $i\in I_R^+$.
\end{lemma}

\begin{proof}
Apply the same affine normalization to the middle cut
$\ell_n^0$ in the $(x,H)$-plane. Normalize its coefficients
to unit norm, keeping its negative and positive sides, and
pass to a limit. The resulting nonzero functional has the
required weak signs on $(x_i,H_i)$.

If $c_R\ne0$, compose with the inverse of the affine map
$(x,H)\mapsto(x,a_R+b_Rx+c_RH)$ and normalize again.
If $c_R=0$, normalize $u-a_R-b_Rx$. It vanishes on every label
by \eqref{eq:plane}, so both sign conditions hold.
\end{proof}

\section{An affine law for the transverse velocity}\label{sec:affine}

\subsection{The endpoint measure}

Let $\lambda$ be the sum of the endpoint marginals of
$\widehat P$ on $(x,w)$. Thus each point is counted once
per incident pair, as required by \eqref{eq:ave}.
By Lemma~\ref{lem:invariant},
\[
 \lambda_x(dx)=
 \frac{\int|y-x|\,d\xi(y)}{\det A}\,d\xi(x).
\]
The numerator is positive everywhere because $\xi$ is diffuse.
Hence $\lambda_x$ and $\xi$ have the same null sets.
By Lemma~\ref{lem:noloss} and conditional expectation,
$\lambda$ gives no mass to infinite velocities.

Choose open disks $E_+,E_-$ about $d_{1/2},d_{-1/2}$,
sufficiently small that
\[
 \begin{aligned}
 1/4<h(x)<3/4&\quad(z=d_h\in\overline{E_+}),\\
 -3/4<h(x)<-1/4&\quad(z=d_h\in\overline{E_-})
 \end{aligned}
 \qquad(0\le x\le1).
\]
This is possible because $A$ is invertible. The disks are
in prefix coordinates.

\begin{lemma}\label{lem:signs-on-disks}
For every sufficiently large fixed averaging scale $R$,
$\Psi_R$ can be chosen so that every endpoint with abscissa
in the interior of $J$ of a limiting pair mark in $RE_+$
satisfies $\Psi_R(x,u_c(w))\ge0$. For marks in $RE_-$, every
endpoint with abscissa in the interior of $J$ satisfies the
reverse inequality.
\end{lemma}

\begin{proof}
For a mark in $RE_+$, compare the strict prefix of its
original line with $C_n^0,C_n^+$ using the tests in the two
outside margins of $J$. If $z_{ij}/R=d_h\in E_+$ and $f$ is either margin test,
the main terms in the two comparisons, after division by $R$, are
\[
 \int fh\,d\xi \quad\text{and}\quad \int f(1-h)\,d\xi.
\]
Each exceeds $\tfrac14\int f\,d\xi>0$. By \eqref{eq:counts} and
\eqref{eq:actual}, both count differences are strictly positive
uniformly over these pairs.
For large fixed $R$ and then large $n$, its line lies
strictly between the middle and upper lines throughout $J$.
For $RE_-$ it lies between the lower and middle lines.
The comparison is valid even when several points lie on the
original line. Its prefix is strict, the comparison cuts avoid
all labels, and the weighted gains still supply points witnessing
strict order on the two margins.

Fix the subsequence used to obtain $\Psi_R$. Vague convergence
approximates every limiting mark in an open disk by finite
marks there. An endpoint with limiting abscissa interior to
$J$ eventually belongs to the appropriate subset of $S_n$.
There are only $m_R$ labels, so a further subsequence gives the
endpoint one fixed index. Its weak sign follows from
\eqref{eq:separate}.

The subsequences and auxiliary scales $S$ may depend on
fixed $R$, but all finite processes converge to the same
coupled limit. Thus these signs hold in that limiting process
before we let $R\to\infty$.
\end{proof}

\begin{lemma}\label{lem:affine-endpoint-law}
For the fixed interval $J$, there are $\alpha_J,\beta_J\in\R$
such that $u_c(w)=\alpha_J+\beta_Jx$ for
$\lambda$-almost every $(x,w)$ with $x\in J$.
\end{lemma}

\begin{proof}
Along a subsequence of averaging scales, the unit coefficient
vectors of $\Psi_R$ converge to those of a nonzero functional
$\Psi_*$. Equation \eqref{eq:ave} gives endpoint measures in
$RE_+,RE_-$, divided by $R^2$, tending respectively to
$|E_+|\lambda,|E_-|\lambda$. The disk indicators may be
approximated by continuous tests because their boundaries
have zero area. These are precisely the endpoint counts
with pair multiplicities.

We claim
\begin{equation}\label{eq:support}
 \Psi_*(x,u_c(w))=0
 \quad\text{for }\lambda\text{-almost every }(x,w),\quad x\in J.
\end{equation}
If the value is negative on a positive-measure set with
$x$ interior to $J$, finiteness of the velocities supplies
a bounded neighbourhood of positive measure where it is
bounded away from zero. Convergence of the coefficients
makes $\Psi_R$ negative there for large $R$. A nonnegative
continuous test supported in that neighbourhood and
\eqref{eq:ave} force an endpoint from $RE_+$ into it,
contrary to Lemma~\ref{lem:signs-on-disks}. Positive values
are excluded using $RE_-$. The endpoints of $J$ are null.

If the coefficient of $u$ in $\Psi_*$ were zero, a nonzero affine
function of $x$ would vanish on a set of positive measure for the
diffuse measure $\lambda_x$. This is impossible. Solving
\eqref{eq:support} for $u$ proves the lemma.
\end{proof}

Take a countable nested family of closed intervals $J$
exhausting the interval between the extremes of $\spt\xi$,
each with positive mass inside and on both sides. Such a
family exists by diffuseness, and the extremes are null.
The affine functions agree on overlaps, which have positive
diffuse abscissa measure. Thus, almost surely, for one pair
$\alpha,\beta$ depending on the realization,
\[
 u_c(w)=\alpha+\beta x
 \quad\text{for }\lambda\text{-almost every }(x,w).
\]

\subsection{Returning to the conditional velocity law}

\begin{proof}[Proof of Proposition~\ref{prop:trans}]
Project both endpoints of $\widehat P$ under
$(x,w)\mapsto(x,u_c(w))$. Their transverse coordinates are
now functions of their abscissas, so \eqref{eq:invariant}
identifies the projected pair measure as
\[
 \ind_{x<y}\frac{y-x}{\det A}\,
       \kappa(dx,du)\kappa(dy,du'),\qquad
 \kappa(dx,du)=\xi(dx)\delta_{\alpha+\beta x}(du).
\]
This requires no independence of the original velocity marks.
Although we obtained the coefficients by subsequences, the
probability $\kappa$ is $\Inv$-measurable. To recover it, divide
the projected pair measure by $(y-x)/\det A$ on $x<y$, add its
transpose and take the first marginal. Its abscissa law is diffuse,
so the diagonal has zero product mass.

Let $\lambda_p^u$ be the same projection of $\Lambda_p$.
Define this projection arbitrarily at infinite velocities, which
have zero intensity. Since $c$ is a function of $q$,
\eqref{eq:meancomponent} identifies the conditional mean of the
projected $\widehat P$ given $q$ with the projection of $\mathcal P_q$. Divide on
$y-x\ge\varepsilon$, exhaust $x<y$, and add the transpose,
as in \eqref{eq:squares}. Both abscissa marginals are $\xi$,
so no diagonal mass remains, and
\[
 \E[\kappa\otimes\kappa\mid q]
       =\lambda_p^u\otimes\lambda_p^u.
\]
For bounded continuous $f$, testing first with $f$ in one
variable and then in both shows
\[
 \E\left[\left.\int f\,d\kappa\right|q\right]
       =\int f\,d\lambda_p^u,\qquad
 \E\left[\left.\left(\int f\,d\kappa\right)^2\right|q\right]
       =\left(\int f\,d\lambda_p^u\right)^2.
\]
Thus the conditional variance is zero. A countable determining
family gives $\kappa=\lambda_p^u$ almost surely.

Consequently $\lambda_p^u$ is concentrated on an affine
graph for almost every $q\in Q$. This is measurable, for
example by testing whether three independent samples are collinear
with probability one. Indeed, conditional on almost any first
two samples, their abscissas are distinct and the third sample then
lies almost surely on their line. Cover
$A\mathcal O$ by countably many contained closed squares
and use the invertible change $q=Ap$ to obtain
\eqref{eq:trans}.
\end{proof}

\section{Identifying the projective field}\label{sec:identify}

\subsection{From conditional measures to a field}

\begin{lemma}\label{lem:velocityfield}
Let $\xi$ be a diffuse probability measure on $[0,1]$, and
$\nu_{x,Y}$ a measurable probability kernel on $\R^2$.
Suppose
\[
 \Lambda_p(dx,dw)=\xi(dx)\nu_{x,a+cx}(dw),
 \qquad p=(a,c)^T\in\mathcal O,
\]
satisfies \eqref{eq:trans} for almost every $p$.
Then $\nu_{x,Y}$ is a point mass for $\xi(dx)dY$-almost
every $(x,Y)\in[0,1]\times(0,1)$. Its value defines a finite
measurable field $w=(u,v)$, and there are measurable
$\alpha,\beta$ such that, for almost every $(a,c)\in\mathcal O$,
\begin{equation}\label{eq:affineline}
 v(x,a+cx)-c\,u(x,a+cx)=\alpha(a,c)+\beta(a,c)x
 \qquad\text{for }\xi\text{-almost every }x.
\end{equation}
\end{lemma}

\begin{proof}
The coefficients in \eqref{eq:trans} can be chosen measurably.
Interpolate the transverse coordinates of two independent
$\Lambda_p$ samples, assigning arbitrary coefficients when the
two abscissas coincide, an event of probability zero. For almost
every $p$, the resulting coefficients are almost surely constant. Applying $\arctan$, averaging and applying
$\tan$ gives measurable versions.

The change $a=Y-cx$ has Jacobian one in $(Y,c)$.
Fubini's theorem therefore implies that, for almost every
$(x,Y)$ and almost every admissible $c$, $\nu_{x,Y}$ is
concentrated on
\[
 w^{(2)}-cw^{(1)}
       =\alpha(Y-cx,c)+\beta(Y-cx,c)x.
\]
For $0<Y<1$, the admissible slopes contain an interval about
zero. Two distinct such slopes give lines in the velocity
plane meeting in one point, on which the kernel is concentrated.
Its coordinates are measurable, for instance by integrating
$\arctan w^{(j)}$ and taking tangents. Another application
of Fubini gives \eqref{eq:affineline}.
\end{proof}

\subsection{Boundedness on an interior strip}

\begin{lemma}\label{lem:interiorbounded}
Let $\xi$ be a diffuse probability measure on $[0,1]$.
Every measurable field that is finite almost everywhere and satisfies
\eqref{eq:affineline} is essentially bounded with respect to
$\xi(dx)\,dY$ on $[0,1]\times K$ for each compact interval
$K\subset(0,1)$.
\end{lemma}

\begin{proof}
Choose
\[
 0<c_0<\operatorname{dist}(K,\{0,1\}),\qquad
 C_-=[-c_0,-c_0/2],\quad C_+=[c_0/2,c_0],
\]
each of length $\ell=c_0/2$. For $Y\in K$, $x,x'\in[0,1]$
and $c\in C_-\cup C_+$, the height $Y+c(x'-x)$ lies in
$(0,1)$, so $(Y-cx,c)\in\mathcal O$.

Choose three compact abscissa intervals of positive mass
separated by more than $3d$, and let $b>0$ be their least
mass. For every $x$, at least two intervals have distance
at least $d$ from $x$. Since the field is finite almost
everywhere, choose $V_0\ge1$ with
\[
 (\xi\otimes dY)\{|w|>V_0\}<db\ell/4.
\]
For either slope interval $C$ and any chosen abscissa
interval $I$ at distance at least $d$ from $x$,
\[
 \int_C\int_I
 \ind_{\{|w(x',Y+c(x'-x))|>V_0\}}\,d\xi(x')\,dc
 \le d^{-1}(\xi\otimes dY)\{|w|>V_0\}<b\ell/4.
\]
This follows by changing from $c$ to height, with Jacobian
of absolute value at least $d$.
The slopes in $C$ for which the velocity exceeds $V_0$ in norm
at $\xi$-almost every $x'\in I$ form a set of measure less
than $\ell/4$. For a set of slopes of measure greater than
$\ell/2$, both intervals thus contain a positive $\xi$-measure
set of points with velocity bounded by $V_0$.

For almost every $(x,Y)$, Fubini also makes
\eqref{eq:affineline} valid at that point and almost everywhere
along the line, for almost every slope. Choose one eligible
slope in each of $C_-,C_+$. For either chosen slope define
\[
 F_c(x')=v(x',Y+c(x'-x))-c\,u(x',Y+c(x'-x)).
\]
In the two intervals choose $x_1<x_2$ where the field has norm
at most $V_0$ and \eqref{eq:affineline} holds. Thus
\[
 F_c(x)=\frac{x_2-x}{x_2-x_1}F_c(x_1)
        +\frac{x-x_1}{x_2-x_1}F_c(x_2).
\]
This identity also applies if $x$ lies outside $[x_1,x_2]$.
Since $x_2-x_1>3d$ and each numerator has absolute value at
most one,
\[
 |v(x,Y)-c\,u(x,Y)|\le V_1,
 \qquad V_1=2(1+c_0)V_0/(3d).
\]
The two slopes differ by at least $c_0$, hence
\[
 |u(x,Y)|\le2V_1/c_0,\qquad |v(x,Y)|\le3V_1.
\]
These constants are independent of $(x,Y)$.
\end{proof}

\subsection{Classification of the field}

\begin{proposition}\label{prop:projectiveclassification}
Let $\xi$ be a diffuse probability measure on $[0,1]$.
Every measurable field that is finite almost everywhere and satisfies
\eqref{eq:affineline} agrees $\xi(dx)dY$-almost everywhere with a field of the
form \eqref{eq:pgl}.
\end{proposition}

\begin{proof}
Fix an open interval $J$ and a compact interval $K\subset(0,1)$
with $\overline J\subset\operatorname{int}K$.
By Lemma~\ref{lem:interiorbounded}, we may take a bounded
representative on $[0,1]\times K$. Changing the field on a null
set preserves \eqref{eq:affineline} by Fubini and $Y=a+cx$.
Restrict the field to this strip, extend by zero, and convolve in
$Y$ with a smooth approximate identity $\varphi_\epsilon$
supported on $[-\epsilon,\epsilon]$. Take $\epsilon$ and $|c|$
less than half the distance from $\overline J$ to the complement
of $K$, so that all heights used with $a\in J$ stay in $K$.

Put $E=\operatorname{span}\{1,x\}\subset L^2(\xi)$.
Convolving \eqref{eq:affineline} in $a$ gives
\[
 T_\epsilon(a,c)(x)
       =v_\epsilon(x,a+cx)-c\,u_\epsilon(x,a+cx)\in E.
\]
Indeed for almost every $c$ the function of $x$ in
\eqref{eq:affineline} belongs to $E$ for almost every intercept
used in the convolution. Testing the left side against $E^\perp$
and using Fubini shows that its convolution still lies in $E$.
Boundedness on the strip suffices for this argument. For each
fixed $\epsilon$ the smoothed vertical derivatives are uniformly
bounded, so
$T_\epsilon$ is smooth as an $L^2(\xi)$-valued function.
Its inclusion in the closed subspace $E$ extends from almost
every parameter to every parameter by continuity.

Suppress $\epsilon$ and use primes for $Y$ derivatives.
Differentiation at $c=0$ gives
\[
 x^jv^{(j)}-j x^{j-1}u^{(j-1)}\in E,
 \qquad j=0,1,2,3,
\]
with the second term absent at $j=0$. The first two cases give
\[
 v=P(Y)+xQ(Y),\qquad
 u=R(Y)+xS(Y)+x^2Q'(Y).
\]
To see the second formula, use $xv'-u\in E$ and absorb its
affine terms into $R+xS$. All coefficients are smooth, since the
Gram matrix of $1,x$ in $L^2(\xi)$ is $A$ and is invertible.
For $j=2$,
\[
 -2xR'+x^2(P''-2S')-x^3Q''\in E,
\]
so $P''=2S'$ and $Q''=0$. Here coefficient comparison is
valid because a polynomial vanishing on a diffuse measure
has infinitely many roots and is identically zero.
Using $Q''=0$ in the case $j=3$ gives
\[
 -3x^2R''+x^3(P'''-3S'')\in E,
\]
whence $R''=0$ and $P'''=3S''$. Differentiating $P''=2S'$
also gives $P'''=2S''$, so $S''=P'''=0$. Integration yields
\begin{align*}
 v(x,Y)&=p_0+p_1Y+p_2Y^2+q_0x+q_1xY,\\
 u(x,Y)&=r_0+r_1Y+s_0x+p_2xY+q_1x^2.
\end{align*}
This is \eqref{eq:pgl}, with
\[
 d=\begin{pmatrix}r_0\\p_0\end{pmatrix},\qquad
 M=\begin{pmatrix}s_0&r_1\\q_0&p_1\end{pmatrix},\qquad
 e=\begin{pmatrix}q_1\\p_2\end{pmatrix}.
\]

Projective fields form a finite-dimensional closed subspace
of $L^2(\xi\otimes dY;\R^2)$ on $[0,1]\times J$.
The smoothed fields converge there to the original field,
which is therefore projective on this strip. Exhaust $(0,1)$
by nested open intervals $J$. The coefficients agree on overlaps
because the difference vanishes almost everywhere, first forcing its
polynomial coefficients in $x$ to vanish by diffuseness,
and then forcing their polynomial dependence on $Y$ to
vanish identically. One projective field represents $w$
throughout the square.
\end{proof}

\begin{proof}[Proof of Theorem~\ref{thm:main}]
Starting from a first failure at clique size $t+1$, we obtained
the probability measure $\mu$ in \eqref{eq:joint}.
Proposition~\ref{prop:trans} and Lemma~\ref{lem:velocityfield}
show that $\mu$ is carried by a field satisfying
\eqref{eq:affineline}. By Proposition~\ref{prop:projectiveclassification}
there is one projective field $W$ with
$\mu\{(x,Y,w):w=W(x,Y)\}=1$. This contradicts
Lemma~\ref{lem:nonprojectivelimit}.
\end{proof}

\section*{Acknowledgements}
The author used GPT-6.1 Sol and GPT-6 Astra as aids in developing
and checking parts of the argument and in revising the exposition.
The assistance included checks of the finite-field reduction
(Section~\ref{sec:rigid}), the sweep construction
(Section~\ref{sec:sweep}), the local limit
(Section~\ref{sec:local}), and the field classification
(Section~\ref{sec:identify}). The author directed the work and
is responsible for the mathematical content and the final manuscript.

\end{document}